\documentclass[11pt,letterpaper]{amsart}

\usepackage{amsmath}
\usepackage{graphicx}
\usepackage{amsmath,amssymb,amsfonts,amsthm,graphicx,amsopn,mathrsfs}
\usepackage[shortlabels]{enumitem}
\usepackage{tikz-cd}
\usepackage{tikz}
\usepackage{stmaryrd,url}
\usepackage{mathdots, verbatim,mathtools}
\usepackage{array,float}
\usepackage{fullpage}
\usepackage[utf8]{inputenc}
\usepackage{multirow}
\usepackage[normalem]{ulem}
\usepackage{algorithmic,algorithm}
\usepackage{caption}

\tikzstyle{nodal}=[circle,draw,fill=black,inner sep=0pt, minimum width=4pt]
\tikzstyle{half-fiber}=[rectangle,draw=black,thick,inner sep=0pt, minimum width=5pt, minimum height=5pt]
\tikzset{double distance = 2pt}

\DeclareMathOperator{\GL}{GL}

\DeclareMathOperator{\rk}{rk}
\DeclareMathOperator{\Aut}{Aut}
\DeclareMathOperator{\Bir}{Bir}
\DeclareMathOperator{\id}{id}

\DeclareMathOperator{\disc}{disc}

\DeclareMathOperator{\Pic}{Pic}
\DeclareMathOperator{\NS}{NS}

\DeclareMathOperator{\Or}{O}

\usepackage[sorting=nyc,doi=false,isbn=false,url=false,giveninits=true,maxbibnames=99]{biblatex}

\DeclareSortingTemplate{nyc}{
  \sort{
    \field{presort}
  }
  \sort[final]{
    \field{sortkey}
  }
  \sort{
    \field{sortname}
    \field{author}
    \field{editor}
    \field{translator}
    \field{sorttitle}
    \field{title}
  }
  \sort{
    \field{sortyear}
    \field{year}
  }
  \sort{\citeorder}
}

\AtEveryBibitem{%
\ifentrytype{article}{
    \clearfield{number}
}{}
}
\renewbibmacro{in:}{%
  \ifentrytype{article}{}{\printtext{\bibstring{in}\intitlepunct}}}
\AtEveryBibitem{%
\ifentrytype{book}{
    \clearfield{pages}
}{}
}

\usepackage{hyperref}
\usepackage{cleveref}

\title{Minimal dynamical degrees on projective hyper-Kähler manifolds}
\author{Gebhard Martin}
\address{Gebhard Martin:
Mathematisches Institut, Universit\"at Bonn, Endenicher Allee 60, 53115 Bonn, Germany.}
\email{gmartin@math.uni-bonn.de}

\author{Giacomo Mezzedimi}
\address{Giacomo Mezzedimi:
Mathematisches Institut, Universit\"at Bonn, Endenicher Allee 60, 53115 Bonn, Germany.}
\email{mezzedim@math.uni-bonn.de}

\date{\today}

\newcommand{\QQ}{\mathbb{Q}}
\newcommand{\RR}{\mathbb{R}}
\newcommand{\ZZ}{\mathbb{Z}}
\newcommand{\FF}{\mathbb{F}}
\newcommand{\CC}{\mathbb{C}}

\newcommand{\HH}{\mathbb{H}}

\newcommand{\ko}{\mathcal{O}}

\newcommand{\Kum}{\mathrm{Kum}}
\newcommand{\Mon}{\mathrm{Mon}}
\newcommand{\Hdg}{\mathrm{Hdg}}
\newcommand{\et}{\text{ét}}

\usepackage{thmtools}

\declaretheorem[name=Theorem,numberwithin=section]{theorem}
\declaretheorem[name=Proposition,sibling=theorem]{proposition}
\declaretheorem[name=Lemma,sibling=theorem]{lemma}
\declaretheorem[name=Corollary,sibling=theorem]{corollary}
\declaretheorem[name=Question,sibling=theorem]{question}

\declaretheoremstyle[
  bodyfont=\normalfont,
  headfont=\bfseries,
  spaceabove={.5\baselineskip plus .2\baselineskip},
  spacebelow={.5\baselineskip plus .2\baselineskip}
]{definitionstyle}

\declaretheorem[
  name=Definition,
  sibling=theorem,
  style=definitionstyle
]{definition}

\declaretheoremstyle[
  bodyfont=\normalfont,
  headfont=\bfseries,
spaceabove={.5\baselineskip plus .2\baselineskip},
  spacebelow={.5\baselineskip plus .2\baselineskip}
]{remarkstyle}

\declaretheorem[
  name=Remark,
  sibling=theorem,
  style=remarkstyle
]{remark}

\begin{document}

\maketitle
\begin{abstract}
We determine the minimal first dynamical degrees $>1$ of birational automorphisms of complex projective hyper-K\"ahler manifolds in all four known deformation types.
Along the way, we study the unique $(U \oplus A_4)$-polarized ${\rm OG}6$-manifold and we investigate new dynamical degrees in positive characteristics arising from supersingular abelian surfaces with minimal entropy.
\end{abstract}

\section{Introduction}
Let $X$ be a smooth projective variety over an algebraically closed field $k$ and let $f \colon X \dashrightarrow X$ be a birational automorphism.
The \emph{(first) dynamical degree} of $f$ is defined as
$$
\lambda(f) = {\rm lim}_{n \to \infty} ((f^n)^*H.H^{\dim(X)-1)})^{1/n},
$$
where $H$ is any ample divisor on $X$.
If $f$ is \emph{algebraically $1$-stable}, that is, if $(f^n)^* = (f^*)^n$ holds on ${\rm NS}(X)$ for all $n$, then $\lambda(f)$ coincides with the spectral radius of $f^*$ on ${\rm NS}(X)_{\mathbb{C}}$. If $K_X$ is nef, then $f$ is an isomorphism in codimension $1$ \cite[Theorem A.1]{lin.shinder} and $f$ is automatically algebraically $1$-stable. If $X$ is a surface, then $f$ is algebraically $1$-stable on a suitable blow-up of $X$ \cite{diller.favre}.

If $X$ is a projective hyper-K\"ahler manifold over $\mathbb{C}$, then ${\rm NS}(X) = \Pic(X)$ equipped with the restriction of the Beauville--Bogomolov--Fujiki form \cite{beauville} is a hyperbolic lattice of signature $(1,\rho(X)-1)$, hence $\lambda(f)$ is either $1$, a reciprocal quadratic integer, or a Salem number.
In \cite[Question 1.4]{oguiso.remark}, Oguiso asks which Salem numbers can occur as dynamical degrees of (birational) automorphisms of hyper-K\"ahler manifolds. In this article, we give a partial answer to this question by determining the minimal possible $\lambda(f) > 1$ in each of the four known deformation types. We summarize the relevant small Salem numbers in \Cref{tableSalem} of the appendix. Our main result is the following:

\begin{theorem} \label{thm:intro.1}
Let $\Gamma$ be one of the four known deformation types of projective hyper-K\"ahler manifolds. Let 
\begin{eqnarray*}
\lambda_{\Gamma,{\rm min},\mathbb{C}} & \coloneqq &  {\rm min} \{\lambda(f) >1 \mid X \text{ projective of type } \Gamma \text{ over } \mathbb{C}, f \in {\rm Bir}(X) \}.
\end{eqnarray*}
Then, $\lambda_{\Gamma,{\rm min},\mathbb{C}}$ is as in \Cref{table1}.
\end{theorem}

\renewcommand{\arraystretch}{1.2}
\begin{table} [H]
\centering 
\begin{tabular}{|l|c|} 
\hline
Deformation type $\Gamma$ 
& $\lambda_{\Gamma,{\rm min},\mathbb{C}}$ \\
\hline\hline 
${\rm K3}^{[n]}$  & $\lambda_{10}$ \\
${\rm Kum}^{n}$  & $\lambda_4$ \\
${\rm OG}6$ &  $\lambda_6'$ \\
${\rm OG}10$ & $ \lambda_{10}$ \\
\hline
\end{tabular}
\caption{Minimal dynamical degrees $>1$ on projective hyper-K\"ahler manifolds}
\label{table1}
\end{table}

\begin{remark}
In the cases of ${\rm K3}^{[n]}$, ${\rm OG}10$, and ${\rm Kum}^n$, there are examples of birational automorphisms with minimal dynamical degree that are \emph{induced} (see \Cref{thm:induced.automorphisms}) from an automorphism of a K3 or abelian surface.

The entries for ${\rm K3}^{[n]}$ and ${\rm OG}10$ in \Cref{table1} follow easily from work of McMullen \cite{mcmullen.inventiones} on the K3 case and the fact that $\lambda_{10}$ is known to be the smallest Salem number of degree at most $44$ \cite{Mossinghoff}, which is larger than the possible Picard rank of any known hyper-K\"ahler manifold.

The entry for ${\rm Kum}^{n}$ follows from work of McMullen \cite[Theorem 1.3]{mcmullen.glue} combined with the fact that $\lambda_4$ is the smallest Salem number of degree at most $4$ and that the Picard rank of ${\rm Kum}^n$ varieties over the complex numbers is at most $5$.
\end{remark}

Thus, the main work of this article is the entry for ${\rm OG}6$ in \Cref{table1}. If $X$ is of type ${\rm OG}6$, then $\rho(X) \leq h^{1,1}(X) = 6$, so the two smallest dynamical degrees that could appear are $\lambda_6$ and $\lambda_6'$ of \Cref{tableSalem}. Combining the theory of $P$-lattices (see \Cref{sec:Plattices}) with the Torelli theorem \cite{verbitsky.torelli,markman.survey} for ${\rm OG}6$ varieties, we show:

\begin{theorem} [\Cref{thm:main}] \label{thm:intro.2}
Let $\lambda_6'$ be the second smallest Salem number of degree $6$, $X$ a projective hyper-Kähler manifold of type ${\rm OG}6$, and $f$ a birational automorphism of $X$.
\begin{enumerate}
    \item If $\lambda(f)>1$, then $\lambda(f)\ge \lambda_6'$.
    \item Up to isomorphism, there exists a unique projective hyper-Kähler manifold $X^\dagger$ of ${\rm OG}6$ type admitting $f\in \Bir(X^\dagger)$ with $\lambda(f)=\lambda_6'$. Moreover, $\Pic(X^\dagger)\cong U\oplus A_4$.
\end{enumerate}
\end{theorem}

In contrast to the picture over $\mathbb{C}$, we show in \Cref{sec:posChar} that the smaller Salem number $\lambda_6 < \lambda_6'$ of degree $6$ is realized as the dynamical degree of an automorphism of an abelian surface for a set of characteristics of positive density. Using this, we construct examples of non-liftable birational automorphisms on ${\rm OG}6$ and ${\rm Kum}^n$-varieties in positive characteristics (see \Cref{thm:nonliftableOG6} and \Cref{thm:nonliftableKumn} for the precise statement). Together with \cite{bedford.kim,blanc.cantat,lehmerEnriques,mcmullen.blowups,mcmullen.inventiones,oguiso.yu}, this finishes the determination of minimal dynamical degrees $> 1$ for birational automorphisms of smooth projective surfaces, where the minimum is taken over all algebraically closed fields. Recall that $\lambda(f) > 1$ is only possible for birational automorphisms of rational, K3, Enriques, or abelian surfaces \cite[Proposition 1]{cantat}. The following theorem is a consequence of \Cref{thm:lambda6.abelian}:

\begin{theorem}
Let $\Gamma \in \{ {\rm rational},{\rm K3},{\rm Enriques},{\rm abelian}\}$. Let 
\begin{eqnarray*}
 \lambda_{\Gamma,{\rm min}} & \coloneqq & {\rm min} \{\lambda(f)>1 \mid X \text{ of type } \Gamma \text{ over some } k, f \in {\rm Bir}(X) \}, \text{ and }\\
\lambda_{\Gamma,{\rm min},\mathbb{C}} & \coloneqq &  {\rm min} \{\lambda(f)>1 \mid X \text{ of type } \Gamma \text{ over } \mathbb{C}, f \in {\rm Bir}(X) \}.
\end{eqnarray*}
Then,  $\lambda_{\Gamma,{\rm min}}$ and $\lambda_{\Gamma,{\rm min},\mathbb{C}}$ are as in \Cref{table2}.
\end{theorem}

\renewcommand{\arraystretch}{1.2}
\begin{table} [h!]
\centering 
\begin{tabular}{|l|c|c|} 
\hline
$\Gamma$ 
& $\lambda_{\Gamma,{\rm min}}$ & $\lambda_{\Gamma,{\rm min},\mathbb{C}}$ \\
\hline\hline 
rational & $\lambda_{10}$ &$\lambda_{10}$ \\
K3  & $\lambda_{10}$ & $\lambda_{10}$ \\
Enriques &  $\lambda_{10}$ & $\tau_8$ \\
abelian & $\lambda_6$ & $ \lambda_{4}$ \\
\hline
\end{tabular}
\caption{Minimal dynamical degrees $> 1$ on smooth projective surfaces}
\label{table2}
\end{table}

\begin{remark}
We note that, for certain choices of fixed prime $p > 0$, the problem of determining
$$
\lambda_{\Gamma,{\rm min},p} = {\rm min} \{\lambda(f)>1 \mid X \text{ of type } \Gamma \text{ over } k \text{ of characteristic } p > 0, f \in {\rm Bir}(X) \}$$
is more subtle. For example, \cite[Corollary 1.4]{brandhorst.elkies} shows that
$$
\lambda_{{\rm K3},{\rm min},p} = \lambda_{10} 
$$
for $p \neq 2,3,7$, but the remaining three cases seem to be open.
\end{remark}

\begin{remark} \label{rmk: poschar}
Let us say that a smooth projective variety $X$ over a field of characteristic $p > 0$ is of type $\Gamma \in \{ {\rm OG}6,{\rm OG}10,{\rm K3}^{[n]}, {\rm Kum}^{n}\}$ if it lifts to a complex hyper-K\"ahler manifold of the corresponding type. 

Using the generalized Fujiki relations, one can show that such a variety carries a hyperbolic quadratic form $q$ on ${\rm Num}(X)$ compatible with the BBF form of a lift (see e.g. \cite[Section 3]{fu.tate} for some good properties of $q$ if $p$ is large enough). We do not know whether $q$ is invariant under the action of $\Bir(X)$, but assuming this for the rest of this remark, we again have that $\lambda(f)$ is either $1$, a reciprocal quadratic integer, or a Salem number.
We can then define $\lambda_{\Gamma,{\rm min}}$ and $\lambda_{\Gamma,{\rm min},p}$ as in the case of surfaces.

Since $\lambda_{10}$ is the smallest Salem number of degree at most $44$, we have $\lambda_{\Gamma,{\rm min}} = \lambda_{10}$ for $\Gamma \in \{{\rm K3}^{[n]},{\rm OG}10\}$. Since ${\rm Kum}^n$-type varieties have second Betti number $7$, their Picard rank is at most $7$, hence the Salem numbers that appear as (first) dynamical degrees have degree at most $6$. Thus, $\lambda_6 \leq \lambda_{{\rm Kum}^n,{\rm min}}$ and \Cref{thm:nonliftableKumn} shows that equality holds.

While \Cref{thm:nonliftableOG6} shows that $\lambda_{{\rm OG}6,{\rm min}} \leq \lambda_6 < \lambda_{{\rm OG}6,{\rm min},\mathbb{C}}$, it is not clear a priori whether the first inequality is strict, since the Picard rank of an ${\rm OG}6$-variety in positive characteristic can be $8$ and there are two Salem numbers of degree $8$ that are smaller than $\lambda_6$. By computing the discriminant of their corresponding principal lattice, it is straightforward to exclude these two smaller Salem numbers; therefore one can obtain that $\lambda_{{\rm OG}6,{\rm min}}  = \lambda_6$, conditionally on the invariance of the quadratic form $q$ under the action of $\Bir(X)$. We leave the details to the interested reader.
\end{remark}
 
\subsection*{Acknowledgments} 
We warmly thank Lie Fu for interesting discussions, and Eva Bayer-Fluckiger and Daniel Huybrechts for their comments on a first draft of this article.

\section{Preliminaries}
In this section, we recall the parts of the theory of hyper-K\"ahler manifolds over $\mathbb{C}$ that are important for the proof of \Cref{thm:intro.1}.

\subsection{The known deformation classes of hyper-Kähler manifolds}
Recall that a \emph{hyper-Kähler manifold} is a complex compact simply connected Kähler manifold $X$ with $H^0(X,\Omega_X^2)=\CC\langle \sigma_X \rangle$, with $\sigma_X$ a symplectic holomorphic $2$-form. It follows from the definition that a hyper-Kähler manifold $X$ has trivial canonical bundle $\omega_X \cong \ko_X$ and even dimension $2n$. The hyper-Kähler manifolds of dimension $2$ are precisely the K3 surfaces. Analogously to the surface case, the second cohomology group $H^2(X,\ZZ)$ of a hyper-Kähler manifold admits a lattice structure, induced by the Beauville--Bogomolov--Fujiki form $q_{X}$, of signature $(3,b_2(X)-3)$. Both $H^2(X,\ZZ)$ and the quadratic form $q_X$ are invariant under deformation.

In higher dimension, there are only four known deformation classes of hyper-Kähler manifolds: two infinite series, namely those of ${\rm K3}^{[n]}$ and ${\rm Kum}^n$ type, and two sporadic deformation classes due to O'Grady \cite{o.grady.OG6,o.grady.OG10}, in dimension $6$ and $10$. Let us briefly review their construction in the projective setting.

Let $S$ be a projective K3 or abelian surface, and denote by $S^{[n]}\coloneqq {\rm Hilb}^n(S)$ the Hilbert scheme of $n$ points on $S$. If $S$ is a K3 surface and $n\ge 2$, then $S^{[n]}$ is a hyper-Kähler manifold of dimension $2n$, and
$$\Pic(S^{[n]}) \cong \Pic(S)\oplus \langle -2(n-1)\rangle, \qquad H^2(S^{[n]},\ZZ)\cong U^{\oplus 3} \oplus E_8^{\oplus 2} \oplus  \langle -2(n-1)\rangle$$
as abstract lattices. If instead $S$ is an abelian surface, a fiber ${\rm Kum}^{n-1}(S)$ of the Albanese fibration $S^{[n]} \to S$ is a hyper-Kähler manifold of dimension $2n-2$, called the \emph{generalized Kummer manifold associated to $S$}. If $n\ge 2$, we have the isometries of lattices
$$\Pic(\Kum^n(S)) \cong {\rm NS}(S)\oplus \langle -2(n+1)\rangle, \qquad H^2(\Kum^n(S),\ZZ)\cong U^{\oplus 3}\oplus \langle -2(n+1)\rangle.$$
We say that a hyper-Kähler manifold is of ${K3}^{[n]}$ type if it is deformation equivalent to $S^{[n]}$ for $S$ a projective K3 surface, and of \emph{generalized Kummer} type if it is deformation equivalent to $\Kum^n(S)$ for an abelian surface $S$.

The hyper-Kähler manifolds of O'Grady's type are constructed as symplectic resolutions of moduli spaces of sheaves on K3 and abelian surfaces. Let $S$ be a projective K3 or abelian surface, and $\widetilde{H}(S,\ZZ)\coloneqq H^0(S,\ZZ)\oplus H^2(S,\ZZ) \oplus H^4(S,\ZZ)$ its \emph{Mukai lattice}, endowed with the bilinear form such that
$$(r,l,s)\cdot (r',l',s')=l\cdot l' - rs' - r's,$$
of signature $(4,b_2(S)-2)$. As in \cite[Definition~1.5]{perego.rapagnetta.deformation} we define an \emph{OLS triple} as a triple $(S,v,H)$, where
\begin{itemize}
    \item $v\in \widetilde{H}(S,\ZZ)$ is a \emph{Mukai vector} such that $v=2w$, for $w\in \widetilde{H}(S,\ZZ)$ primitive with $w^2=2$;
    \item If $w=(r,l,s)$, we have $r\ge 0$, $l\in {\rm NS}(S)$, and if $r=0$ then $l$ is the class of an effective divisor on $S$;
    \item $H$ is a primitive polarization of $S$ that is $v$-generic (cf. \cite[Definition~2.1]{perego.rapagnetta.deformation}).
\end{itemize}
Now let $(S,v,H)$ be an OLS triple, and denote by $M_v(S,H)$ the moduli space of $H$-semistable sheaves on $S$ with Mukai vector $v$. If $S$ is abelian, denote by $K_v(S,H)$ a fiber of the Albanese fibration $M_v(S,H) \to S \times \widehat{S}$ (cf. \cite[§3.4]{yoshioka.notes}).
By \cite[Theorem~1.6]{perego.rapagnetta.deformation} (which extends O'Grady's results in \cite{o.grady.OG10} and \cite{o.grady.OG6} in the case $v=2(1,0,-1)$) we have that
\begin{itemize}
    \item The moduli space $M_v(S,H)$ admits a symplectic resolution $\widetilde{M}_v(S,H)$ that is a hyper-Kähler manifold of dimension $10$.
    \item The space $K_v(S,H)$ admits a symplectic resolution $\widetilde{K}_v(S,H)$ that is a hyper-Kähler manifold of dimension $6$.
\end{itemize}
All OLS triples $(S,v,H)$ with $S$ a projective K3 (resp. abelian) surface yield hyper-Kähler manifolds that are deformation equivalent.

By \cite[Theorem~3.0.11]{rapagnetta.beauville} and \cite[Corollary~3.5.13]{rapagnetta.topological}, for $v = (2,0,-2)$, if $S$ is a projective K3 surface, we have the isometries of lattices
$$\Pic(\widetilde{M}_v(S,H))\cong \Pic(S)\oplus A_2, \qquad H^2(\widetilde{M}_v(S,H),\ZZ) \cong U^{\oplus 3} \oplus E_8^{\oplus 2} \oplus A_2,$$
while if $S$ is an abelian surface we have
$$\Pic(\widetilde{K}_v(S,H))\cong \Pic(S)\oplus A_1^{\oplus 2}, \qquad H^2(\widetilde{K}_v(S,H),\ZZ) \cong U^{\oplus 3} \oplus A_1^{\oplus 2}.$$
We say that a hyper-Kähler manifold is of \emph{${\rm OG}10$ type} if it is deformation equivalent to $\widetilde{M}_v(S,H)$ for a projective K3 surface $S$ and an OLS triple $(S,v,H)$, and \emph{of ${\rm OG}6$ type} if it is deformation equivalent to $\widetilde{K}_v(S,H)$ for an abelian surface $S$ and an OLS triple $(S,v,H)$.

\subsection{Birational automorphisms of hyper-Kähler manifolds and Salem numbers}
Let $X$ be a hyper-Kähler manifold, and consider $\Lambda_X \coloneqq H^2(X,\ZZ)$ with its Beauville--Bogomolov--Fujiki form $q_X$. Since in this article we will mainly focus on projective hyper-Kähler manifolds, we denote by $\Bir(X)$ the group of bimeromorphic automorphisms of $X$, and we will simply call an element $f\in \Bir(X)$ a \emph{birational automorphism}.

Since birational automorphisms of hyper-Kähler manifolds are \emph{quasi-isomorphisms}, i.e. they are isomorphisms in codimension $1$, they act on $\Lambda_X$ by preserving the quadratic form $q_X$ (see \cite[Lemma 2.6]{huybrechts.basic}). Therefore there is a representation
$$\Bir(X) \to \Or(\Lambda_X),$$
sending $f\in \Bir(X)$ to its induced action $f^*\in \Or(\Lambda_X)$. The pullback action $f^*$ is a Hodge isometry, and therefore it acts on the Hodge structure of weight $2$
$$H^{2,0}(X) \oplus H^{1,1}(X) \oplus H^{0,2}(X)$$
by preserving the summands. Recall \cite[Theorem 2.4 (4)]{OguisoMCM} that $f^*$ acts with finite order on $H^{2,0}(X)\oplus H^{0,2}(X)$. In particular $H^{1,1}(X,\RR) \coloneqq H^{1,1}(X) \cap H^2(X,\mathbb{R})$ has signature $(1,b_2(X)-3)$, and if 
$$\HH_X=\{x\in H^{1,1}(X,\RR) \mid (x,x)=1, \ (x,H)>0\},$$
for an ample class $H \in \Pic(X)$, is its associated hyperbolic space, we obtain a representation
$$\Bir(X) \to \Or(\HH_X)$$
by isometries. By the preceding discussion, the spectral radius of $f^*$ on $H^2(X,\RR)$ is attained on the summand $H^{1,1}(X,\RR)$, and since the orthogonal complement of $\NS(X)$ in $H^{1,1}(X,\mathbb{R})$ is negative definite, it coincides with the first dynamical degree of $f$.

\subsection{Torelli-type theorems for hyper-Kähler manifolds}

Let $X$ be a hyper-Kähler manifold, $\Lambda_X \coloneqq H^2(X,\ZZ)$, denote by $\Mon^2(X)\subseteq \Or^+(\Lambda_X)$ the subgroup of \emph{degree $2$ monodromy operators}, i.e. the isometries induced by \emph{parallel transport operators} (see \cite[Definition~1.1]{markman.survey}), and by $\Mon^2_\Hdg(X)\coloneqq \Mon^2(X)\cap \Or_\Hdg(\Lambda_X)$ the \emph{Hodge monodromy group}, consisting of degree $2$ monodromy operators which induce an isometry of Hodge structures. We will use the following version of the global Torelli theorem (see \cite{huybrechtstorelli,markman.survey, verbitsky.torelli})

\begin{theorem}
Let $X$ and $Y$ be hyper-Kähler manifolds.
\begin{enumerate}
    \item $X$ and $Y$ are bimeromorphic if and only if there exists an integral Hodge isometry $H^2(X,\ZZ)\to H^2(Y,\ZZ)$ which is a parallel transport operator. 
    \item If such an isometry maps a Kähler class of $X$ to a Kähler class of $Y$, then it is induced by an isomorphism.
\end{enumerate}
\end{theorem}

The global Torelli theorem allows us to explicitly describe the automorphism group and the birational automorphism group. Denote by $G_X$ the group of automorphisms of $X$ acting trivially on $\Lambda$. The group $G_X$ is finite by \cite[Proposition~9.1]{huybrechts.basic}, and it is invariant under deformation by \cite[Theorem~2.1]{hassett.tschinkel.hodge}. Furthermore, if $\mathcal{K}_X$ (resp. $\mathcal{BK}_X$) denotes the Kähler (resp. birational Kähler) cone of $X$, we denote 
$$\Aut^*(X)\coloneqq \{f\in \Mon^2_\Hdg(X) \mid f(\mathcal{K}_X)=\mathcal{K}_X\}, \qquad \Bir^*(X)\coloneqq \{f\in \Mon^2_\Hdg(X) \mid f(\mathcal{BK}_X)=\mathcal{BK}_X\}$$
the subgroups of $\Mon^2_\Hdg(X)$ preserving the Kähler and the birational Kähler cone of $X$, respectively. 
As a consequence of the global Torelli theorem we obtain short exact sequences (cf. \cite[Theorem~6.18]{markman.survey})
$$0 \to G_X \to \Aut(X) \to \Aut^*(X) \to 0$$
and
$$0 \to G_X \to \Bir(X) \to \Bir^*(X)\to 0,$$
where the maps $\Aut(X) \to \Aut^*(X)$ and $\Bir(X)\to \Bir^*(X)$ associate to a (birational) automorphism of $X$ its induced action on $\Lambda_X$.

We have an equivalent, often useful presentation of the group $\Bir^*(X)$. Indeed Markman considers in \cite[Theorem~6.18]{markman.survey} the subgroup $W_{\mathcal{BK}_X}\subseteq \Mon^2_\Hdg(X)$ of reflections induced by the roots associated to the walls of the birational Kähler cone, and he shows that
$$\Bir^*(X)\cong \Mon^2_\Hdg(X)/W_{\mathcal{BK}_X}.$$
The situation for the group $\Aut^*(X)$ is in general more complicated, since the group $W_{\mathcal{K}_X}$ of reflections induced by the roots associated to the walls of the Kähler cone need not be inside the Hodge monodromy group (they even need not be integral isometries of $\Lambda_X$). However, for hyper-Kähler manifolds of type ${\rm OG}6$, it turns out that $W_{\mathcal{K}_X}\subseteq \Mon^2_\Hdg(X)=\Or^+_\Hdg(X)$ (cf. \cite[Theorems~1.1~and~1.2]{mongardi.rapagnetta}), and by \cite[Theorem~6.9]{mongardi.rapagnetta} we obtain the presentation
$$\Aut^*(X)\cong \Or^+_\Hdg(X)/W_{\mathcal{K}_X}.$$
Since in this article we will mainly focus on hyper-Kähler manifolds of ${\rm OG}6$ type, let us reformulate a more precise version of the global Torelli theorem for hyper-Kähler manifolds of this type. If $v\in \Pic(X)$ is any vector, its \emph{divisibility} ${\rm div}(v)$ is the positive generator of the ideal $v.\Lambda_X \subseteq \ZZ$.

\begin{theorem}[{\cite[Theorems~1.1,~1.2~and~6.9]{mongardi.rapagnetta}, \cite[Theorem~4.2]{mongardi.wandel}, \cite[Theorem~4.14]{o.grady.theta},\cite[Corollary~1.2]{ling}}] \label{thm:Torelli.OG6}
Let $X$ and $Y$ be hyper-Kähler manifolds of ${\rm OG}6$ type.
\begin{enumerate}
    \item $X$ and $Y$ are biholomorphic if and only if there is an integral Hodge isometry $H^2(X,\ZZ)\to H^2(Y,\ZZ)$.
    \item The walls of the Kähler cone of $X$ are given by the roots $r\in \Pic(X)$ such that either $r^2=-2$ or $(r^2,{\rm div}(r))=(-4,2)$.
    \item The walls of the birational Kähler cone of $X$ are given by the roots $r\in \Pic(X)$ of norm $r^2\in \{-2,-4\}$ and divisibility $2$.
    We have short exact sequences
    $$0 \to (\ZZ/2\ZZ)^8 \to \Bir(X) \to \Or^+_\Hdg(X)/W_{\mathcal{BK}_X} \to 0$$
    and
    $$0 \to (\ZZ/2\ZZ)^8 \to \Aut(X) \to \Or^+_\Hdg(X)/W_{\mathcal{K}_X} \to 0,$$
    where $W_{\mathcal{K}_X}$ and $W_{\mathcal{BK}_X}$ are the subgroups of reflections induced by the roots in (2) and (3), respectively.
\end{enumerate}
\end{theorem}

\subsection{Induced birational automorphisms}

In this short section we review how automorphisms of K3 and abelian surfaces induce (birational) automorphisms on their associated hyper-Kähler moduli spaces. In the following, let $S$ be a projective K3 or abelian surface, and in the abelian case denote by $\Aut(S)$ the group of automorphisms of $S$ preserving the origin.

\begin{theorem} \label{thm:induced.automorphisms}
Let $S$ be a projective K3 or abelian surface, $v=(2,0,-2) \in \widetilde{H}(S,\ZZ)$, $n \geq 2$, and $H$ a $v$-generic polarization of $S$.
\begin{itemize}[leftmargin=1.7cm]
    \item[${\rm (K3}^{[n]} {\rm )}$] If $X= S^{[n]}$, there is an injective homomorphism
    $\Aut(S) \hookrightarrow \Aut(X)$.
    \item[${\rm (}\Kum^n {\rm )}$] If $X= \Kum^n(S)$, there is an injective homomorphism
    $\Aut(S) \hookrightarrow \Aut(X)$.
    \item[{\rm (${\rm OG}6$)}] If $X= \widetilde{K}_v(S,H)$, there is an injective homomorphism
    $\Aut(S)/\langle \pm 1\rangle \hookrightarrow \Bir(X)$.
    \item[{\rm (${\rm OG}10$)}] If $X= \widetilde{M}_v(S,H)$, there is an injective homomorphism
    $\Aut(S) \hookrightarrow \Bir(X)$.
\end{itemize}
The (birational) automorphisms in the image are called \emph{induced} (from $S$). If $f\in \Aut(S)$ induces a (birational) automorphism $\widetilde{f}$ on $X$, in all cases the action of $\widetilde{f}$ on $H^2(S,\ZZ) \subseteq H^2(X,\ZZ)$ coincides with the action of $f$ on $H^2(S,\ZZ)$, and it is trivial on its orthogonal complement in $H^2(X,\ZZ)$.
\end{theorem}
\begin{proof}
The statement for type ${\rm K3}^{[n]}$ can be found in \cite[§3,~Theorem~1~and~its~preceding~discussion]{boissiere.sarti.note}, while for type $\Kum^n$ we refer to \cite[§3.1,~Theorem~3.1~and~Corollary~3.3]{boissiere.NWS.sarti}. 

For ${\rm OG}6$ and ${\rm OG}10$, the situation is slightly more subtle, as $H$ cannot be chosen to be $\Aut(S)$-invariant in general. However, by \cite[Lemma 2.2]{Friedman}, torsion-free rank $2$ sheaves with Mukai vector $v$ that are stable with respect to one $v$-generic polarization but not with respect to another are extensions of certain line bundles that can be parameterized explicitly. This allows one to prove that any $g \in \Aut(S)$ induces an isomorphism between two dense open subsets of $X$ with complement of codimension at least $2$. This yields a well-defined homomorphism $\Aut(S) \to \Bir(X)$. We refer the reader to \cite[Proposition~3.5~and~Remark 3.6]{grossi.induced.OG6} and \cite[Propositions~6.4~and~6.7]{felisetti.giovenzana.grossi} for more details (see also \cite{mongardi.wandel.induced,mongardi.wandel}).
\end{proof}

It follows from \Cref{thm:induced.automorphisms} that, if the automorphism $f$ of the surface $S$ induces a (birational) automorphism $\widetilde{f}$ on the associated hyper-Kähler manifold $X$, then the dynamical degrees $\lambda(f)=\lambda(\widetilde{f})$ coincide.

\section{$P$-lattices} \label{sec:Plattices}

\subsection{$P$-lattices}
In this section we review the theory of lattices over number fields introduced by Bayer-Fluckiger \cite{bayer.fluckiger.lattices.number.fields, bayer.fluckiger.ideal.lattices} and Gross--McMullen \cite{gross.mcmullen, mcmullen.inventiones}. 

Let $P\in \ZZ[x]$ be an irreducible monic reciprocal polynomial of degree $2d$. Let $R \in \mathbb{Z}[t]$ be the \emph{trace polynomial} of $P$, that is, the only polynomial such that $x^dR(x + x^{-1}) = P(x)$. Set 
$$\mathcal{O}_P \coloneqq \mathbb{Z}[x]/(P(x)),\qquad \mathcal{O}_R \coloneqq \mathbb{Z}[t]/(R(t)) \qquad K \coloneqq {\rm Frac}(\mathcal{O}_P), \qquad  k \coloneqq {\rm Frac}(\mathcal{O}_R).$$
We consider $\mathcal{O}_P$ as an $\mathcal{O}_R$-algebra via $t \mapsto x +x^{-1}$. The minimal polynomial of $x \in \mathcal{O}_P$ over $\mathcal{O}_R$ is then $y^2 - ty+1$, hence $\mathcal{O}_P \cong \mathcal{O}_R \oplus x \mathcal{O}_R$ as $\mathcal{O}_R$-module, and the involution
$$a + bx \mapsto \overline{a +bx} \coloneqq  a+bx^{-1} = (a+bt) - bx$$
on $\mathcal{O}_P$ has $\mathcal{O}_R$ as ring of invariants, and similarly $k$ is the field of invariants in $K$.

A \emph{$P$-lattice} is a triple $(L, \langle ~,~\rangle , f)$, where $(L, \langle ~,~ \rangle)$ is a lattice and $f$ is an isometry of this lattice with characteristic polynomial $P$.
Recall that the \emph{codifferent} of $\mathcal{O}_P$ is defined as
$$
\mathfrak{D}_{\mathcal{O}_P}^{-1} \coloneqq \{ a \in K \mid {\rm Tr}_{K/\mathbb{Q}} (ab) \in \mathbb{Z} \text{ for all } b \in \mathcal{O}_P\} \subseteq K
$$
and that $\mathfrak{D}_{\mathcal{O}_P}^{-1} = (P')^{-1} \cdot \mathcal{O}_P$ \cite[Proposition 4.17]{Narkiewicz}.
Let $M$ be a torsion-free rank $1$-module over $\mathcal{O}_P$ together with a Hermitian form $h \colon M \times M \to \mathfrak{D}_{\mathcal{O}_P}^{-1}$.
We set $\Phi(M,h) =(L, \langle~,~\rangle,f)$, where $L = M$ as $\mathbb{Z}$-module, $\langle ~,~\rangle = {\rm Tr}_{K/\mathbb{Q}}( h)$, and $f$ given by multiplication by $x$. We observe that $\Phi$ defines a functor to the category of $P$-lattices.
\begin{proposition} \label{prop: equiv}
The functor $\Phi$ is an equivalence of categories between the category of $P$-lattices and the category of torsion-free rank $1$-modules over $\mathcal{O}_P$ together with a non-degenerate $\mathfrak{D}_{\mathcal{O}_P}^{-1}$-valued Hermitian form.
\end{proposition}
\begin{proof}
The essential inverse is constructed as follows: Given a $P$-lattice $(L,\langle ~,~ \rangle,f)$, let $M$ be $L$ considered as an $\mathcal{O}_P$-module via $x \cdot (-) = f$. Pick a non-zero vector $u \in L$. Since $P$ is irreducible, the orbit $u,ux,\hdots,ux^{2d-1}$ forms a $\mathbb{Q}$-basis of $L_{\mathbb{Q}}$, hence $M_{\mathbb{Q}} = K$. The form $\langle ~,~ \rangle$ extends to $K$ and satisfies $\langle xu,v \rangle = \langle u,\overline{x}v \rangle$. By \cite[Lemma 5.1]{BFGS}, there exists a Hermitian form $h_{\mathbb{Q}} \colon K \times K \to K$ such that $\langle~,~\rangle_{\mathbb{Q}} = {\rm Tr}_{K/\mathbb{Q}}(h_{\mathbb{Q}})$. Let $h$ be the restriction of $h_{\mathbb{Q}}$ to $M$.
Since $\langle~,~\rangle$ takes integer values, $h$ takes values in $\mathfrak{D}_{\mathcal{O}_P}^{-1}$, so we are done.
\end{proof}

On $\mathcal{O}_P$ itself, these Hermitian forms $h$ are easy to write down. Indeed, since $h(u,v) = u\overline{v} h(1,1)$ and $\overline{h(1,1)} = h(1,1)$, the form $h$ is uniquely determined by $h(1,1) \in \mathfrak{D}_{\mathcal{O}_P}^{-1} \cap k^{\times}$. Since ${\rm Tr}_{K/\mathbb{Q}} = {\rm Tr}_{k/\mathbb{Q}} \circ {\rm Tr}_{K/k}$, we have
\begin{eqnarray*}
\mathfrak{D}_{\mathcal{O}_P}^{-1} \cap k^{\times} &=& \{ u \in k^{\times} \mid {\rm Tr}_{K/\mathbb{Q}}(uv) \in \mathbb{Z} \text{ for all } v \in \mathcal{O}_P \} \\
&=& \{u \in k^{\times} \mid  {\rm Tr}_{k/\mathbb{Q}}(u {\rm Tr}_{K/k}(v)) \in \mathbb{Z} \text{ for all } v \in \mathcal{O}_P \} \\
&=& \mathfrak{D}^{-1}_{{\rm Tr}_{K/k}(\mathcal{O}_P)} \setminus\{0\}.
\end{eqnarray*}
Since ${\rm Tr}_{K/k}(a + bx) = 2a + bt$, we have ${\rm Tr}_{K/k}(\mathcal{O}_P) = (2,t) \cdot \mathcal{O}_R$. The latter equals $\mathcal{O}_R$ if and only if $2$ is a unit in $\mathcal{O}_R/(t) \cong \mathbb{Z}/R(0)$, hence if and only if $R(0)$ is odd. Since $R(0) = R(2) = P(1) ~ {\rm mod}~ 2$, this happens if and only if $P(1)$ is odd. Assuming this, we thus have
$$
\mathfrak{D}_{\mathcal{O}_P}^{-1} \cap k^{\times} = \mathfrak{D}_{\mathcal{O}_R}^{-1} \setminus \{0\} = ((R'(t))^{-1} \cdot \mathcal{O}_R) \setminus\{0\}\subseteq k^{\times}.
$$
Thus, in addition to the \emph{principal $P$-lattice $L_0$}, which is $\mathcal{O}_P$ equipped with the form 
$$ \langle u,v \rangle = {\rm Tr}_{K/\mathbb{Q}}\left(\frac{u\overline{v}}{R'(t)}\right),$$
we have the following twists of it:

\begin{definition}
Let $a \in \mathcal{O}_R \setminus \{0\}$. The \emph{$a$-twist of the principal $P$-lattice} is the triple $L_0(a) \coloneqq (L,\langle~,~\rangle,f)$, where
\begin{itemize}
\item $L = \mathcal{O}_P$ as $\mathbb{Z}[x]$-module with $x$ acting as $f$.
\item $\langle u,v\rangle = {\rm Tr}_{K/\mathbb{Q}}(\frac{au\overline{v}}{R'(t)})$
\end{itemize}
\end{definition}

We thus obtain the following version of {\cite[Theorem~5.2]{mcmullen.inventiones}}:

\begin{theorem} \label{thm: classification of P}
Assume that $P(1)$ is odd and $\mathcal{O}_P$ is a PID. Then, every $P$-lattice is of the form $L_0(a)$ for some $a \in \mathcal{O}_R$.
\end{theorem}

\begin{remark}
Note that if $|P(1)P(-1)|$ is square-free (as assumed in {\cite[Theorem~5.2]{mcmullen.inventiones}}), then $P(1)$ is odd, since $P(1) = P(-1) ~{\rm mod} ~ 2$.
\end{remark}

\begin{remark}
Note that, even without any extra assumptions,
all the $L_0(a)$ are even lattices. This is because $u \overline{u} \in \mathcal{O}_R$ for all $u \in \mathcal{O}_P$, and $a/R'(t) \in  \mathfrak{D}_{\mathcal{O}_R}^{-1}$, and so
$$
\langle u,u \rangle = {\rm Tr}_{K/\mathbb{Q}}\left(\frac{au\overline{u}}{R'(t)}\right) = 2 {\rm Tr}_{k/\mathbb{Q}}\left(\frac{au\overline{u}}{R'(t)}\right) \in 2 \mathbb{Z}.
$$
\end{remark}

The following discriminant formula is implicit in \cite{bayer.fluckiger.lattices.number.fields} and \cite{gross.mcmullen}.

\begin{lemma} \label{lem: discriminant twists}
For $a \in \mathcal{O}_R$, we have $A_{L_0(a)} \cong \mathcal{O}_P/(a(x-x^{-1}))$. In particular, ${\rm disc}(L_0(a)) = |{\rm N}_{k/\mathbb{Q}}(a)|^2 \cdot |P(1)P(-1)|$.
\end{lemma}

\begin{proof}
Taking duals with respect to the $a$-twisted trace form, we have
\begin{eqnarray*}
L_0(a)^\vee &=  \left\{ u\in K  \;\middle|\; {\rm Tr}_{K/\mathbb{Q}}(\frac{au\overline{v}}{R'(x+x^{-1})}) \in \mathbb{Z} \text{ for all } v \in \mathcal{O}_P \right\} = a^{-1} \cdot  R'(x+x^{-1})\cdot P'(x)^{-1} \cdot \mathcal{O}_P.
\end{eqnarray*}
Taking derivatives in the relation $x^{d}R(x+x^{-1}) = P(x)$, we obtain the following equality of ideals in $\mathcal{O}_P:$
$$
((x-x^{-1})R'(t)) = (P'(x)).
$$
Thus we can write
$$
L_0(a)^{\vee} = a^{-1} \cdot (x-x^{-1})^{-1} \cdot \mathcal{O}_P,
$$
hence
$$
A_{L_0(a)} \cong \mathcal{O}_P/(a (x-x^{-1})).
$$
For the formula for ${\rm disc}(L_0(a))$, it suffices to observe that
\begin{eqnarray*}
{\rm N}_{K/\mathbb{Q}}(x-x^{-1}) &=& {\rm N}_{k/\mathbb{Q}}(( x-x^{-1})(x^{-1}-x)) = {\rm N}_{k/\mathbb{Q}}((2-t)(2+t)) \\ 
&=& (-1)^d R(2)R(-2) = P(1)P(-1).
\end{eqnarray*}
\end{proof}

We can also quickly detect when two twists of the principal $P$-lattice are isometric. Since $L_0(a) \cong \mathcal{O}_P$ as $\mathcal{O}_P$-modules, any isomorphism $L_0(a) \to L_0(a')$ is given by multiplication by some $u \in \mathcal{O}_P^{\times}$.

\begin{proposition} \label{prop:when.are.twists.isomorphic}
We have
$$
{\rm Isom}(L_0(a'),L_0(a)) = \{  u \in \mathcal{O}_P^{\times} \mid a' = a {\rm N}_{K/k}(u) \}.
$$
In particular, $L_0(a) \cong L_0(a')$ as $P$-lattices if and only if $\frac{a'}{a} \in {\rm N}_{K/k}(\ko_P^\times)$.
\end{proposition}
\begin{proof}
It suffices to observe that multiplication by a unit $u \in \mathcal{O}_P^{\times}$ defines an isometry $L_0(a') \to L_0(a)$ if and only if $a' = au \overline{u} = a {\rm N}_{K/k}(u)$.
\end{proof}

\begin{corollary} \label{cor:parametrizing.twists}
Assume that $P(1)$ is odd and $\mathcal{O}_P$ is a PID. Then, the following hold:
\begin{enumerate}
\item A $P$-lattice $L$ satisfies ${\rm disc}(L) = {\rm disc}(L_0)$ if and only if $L \cong L_0(a)$ with $a \in \mathcal{O}_R^{\times}$.
\item The set of isomorphism classes of $P$-lattices $L$ with ${\rm disc}(L) = {\rm disc}(L_0)$ is in bijection with $\mathcal{O}_R^{\times}/{\rm N}_{K/k}(\mathcal{O}_P^{\times})$.
\end{enumerate}
\end{corollary}

\begin{proof}
For Claim (1), we have $L \cong L_0(a)$ for some $a \in \mathcal{O}_R$ by \Cref{thm: classification of P}. Then, by \Cref{lem: discriminant twists}, we have ${\rm disc}(L) = {\rm disc}(L_0)$ if and only if $|{\rm N}_{K/\mathbb{Q}}(a)| = 1$, hence if and only if $a \in \mathcal{O}_R^{\times}$.
Claim (2) follows from Claim (1) and \Cref{prop:when.are.twists.isomorphic}.
\end{proof}

\begin{remark} \label{rmk:countingunits}
The computation of $\mathcal{O}_R^{\times}/{\rm N}_{K/k}(\mathcal{O}_P^{\times})$ is a classical topic of number theory. For example, if $\mathcal{O}_P = \mathcal{O}_K, \mathcal{O}_R = \mathcal{O}_k$, $K/k$ is ramified and both fields have class number $1$, then
$$
\mathcal{O}_R^{\times}/{\rm N}_{K/k}(\mathcal{O}_P^{\times}) \cong (\mathbb{Z}/2\mathbb{Z})^{r-1},
$$
where $r$ is the number of places of $k$ that ramify in $K$ (see e.g. \cite[Chapter XIII, §4, Lemma 4.1]{lang.cyclotomic}).
\end{remark}

One can also compute the signature of $L_0(a)$ by looking at the roots of $R$.

\begin{proposition}[{\cite[Corollary~8.4]{mcmullen.dynamics}}] \label{prop:signature.twist}
The signature of $L_0(a)$ is $(d+p-q,d-p+q)$, where $p$ (resp. $q$) is the number of roots $\tau$ of $R$ in the interval $[-2,2]$ such that $a(\tau)R'(\tau)>0$ (resp. $a(\tau)R'(\tau)<0$), where we are viewing $a\in \ko_R=\ZZ[t]/(R)$ as a polynomial in $\ZZ[t]$.
\end{proposition}

\subsection{Feasible primes and glue}

In this section we want to extend the notion of feasible primes in \cite[§6]{mcmullen.inventiones} to non necessarily unimodular lattices. We recall the notion of \emph{gluing}. If $L_1$ and $L_2$ are lattices, $H_1\subseteq A_{L_1}$ and $H_2\subseteq A_{L_2}$ are subgroups and $\gamma\colon H_1 \xrightarrow{\sim} H_2$ is an anti-isometry, we obtain the \emph{gluing} $L$ of $L_1$ and $L_2$ along $\gamma$: by definition, the lattice $L$ is the overlattice of $L_1\oplus L_2$ corresponding to the isotropic subgroup $H=\{(x,\gamma(x))\in A_{L_1}\times A_{L_2}\}\cong H_1\cong H_2$, and its discriminant is
$$\disc(L)=\frac{\disc(L_1)\disc(L_2)}{|H|^2}.$$
If a prime $p$ divides $|H|$, we say that the \emph{gluing happens at $p$}.

Now let $f_1\in {\rm O}(L_1)$ and $f_2\in {\rm O}(L_2)$ be isometries. The isometry $(f_1,f_2)$ of $L_1\oplus L_2$ extends to an isometry $f$ of $L$ if and only if it preserves the glue group $H$, or equivalently if and only if
$$\gamma \circ \overline{f_1}|_{H_1} = \overline{f_2}|_{H_2}\circ \gamma,$$
where $\overline{f_i}$, $i=1,2$, denotes the isometry of $A_{L_i}$ induced by $f_i$. We say that the extension $f$ is obtained by \emph{gluing} $f_1$ and $f_2$.

The following criterion will be important.

\begin{lemma}
Let $f_1\in {\rm O}(L_1)$ and $f_2\in {\rm O}(L_2)$ be isometries that glue to an isometry of the gluing $L$ of $L_1$ and $L_2$ along $\gamma\colon H_1\xrightarrow{\sim} H_2$. Denote by $P_1$ and $P_2$ the characteristic polynomials of $f_1$ and $f_2$, respectively.
Then the gluing can only happen at the primes dividing the resultant ${\rm Res}(P_1,P_2)\in \ZZ$.
\end{lemma}
\begin{proof}
Let $p$ be a prime dividing $|H_1|=|H_2|$, and denote by $S_1\subseteq H_1$, $S_2\subseteq H_2$ the $p$-torsion subgroups of $H_1$ and $H_2$, respectively. The groups $S_1$ and $S_2$ are $\FF_p$-vector spaces of finite rank, and the minimal polynomial of $\overline{f_1}|_{S_1}$ (resp. $\overline{f_2}|_{S_2}$) divides the reduction $\overline{P_1}$ of $P_1$ modulo $p$ (resp. the reduction $\overline{P_2}$ of $P_2$ modulo $p$). Hence $\overline{P_1}$ and $\overline{P_2}$ are divisible by the same non-constant polynomial, and thus
$${\rm Res}(\overline{P_1},\overline{P_2}) = {\rm Res}(P_1,P_2) ~{\rm mod}~p =0.$$
\end{proof}

We will mostly use this in the case where $f_2$ is an isometry of finite order, which leads to the notion of \emph{$n$-feasible primes}.
Let $f$ be an isometry of $L$, with characteristic polynomial $P$.
We say that a prime $p$ is \emph{$n$-feasible} (for $P$) if it divides
$$\prod_{\deg(C)\le n}{{\rm Res}(P,C)},$$
where $C$ ranges over all cyclotomic polynomials of degree $\le n$. If $p$ is an $n$-feasible prime, the cyclotomic polynomials $C$ of degree $\leq n$ with $p \mid {\rm Res}(P,C)$ are called \emph{$(n,p)$-feasible}.
The following is an immediate consequence of the previous lemma and the fact that the characteristic polynomial of an isometry of finite order is a product of cyclotomic polynomials:

\begin{corollary} \label{cor:feasible.primes}
Let $f_1$ be an isometry of $L_1$ with characteristic polynomial $P_1$.
Let $L_2$ be a lattice and $L$ a gluing of $L_1$ and $L_2$ such that $f_1$ extends to an isometry of $L$.
Assume that $f_2 = f|_{L_2}$ has characteristic polynomial a product of cyclotomic polynomials (for example, assume that $f_2$ has finite order). Then, the gluing can only happen at the ${\rm rk}(L_2)$-feasible primes. 
\end{corollary}

\subsection{$2$-feasible primes for small Salem numbers of degree $6$.} \label{sec:2.feasible}
For our applications to hyper-Kähler manifolds, it will be important to study the $2$-feasible primes for the Salem polynomials corresponding to the two smallest Salem numbers of degree $6$. In this section, we collect the relevant results that we will need later.
Recall that the five cyclotomic polynomials of degree at most $2$ are
$$
\Phi_1(x) = x-1, \quad \Phi_2(x) = x+1, \quad \Phi_3(x) = x^2+x+1, \quad \Phi_4(x) = x^2+1, \quad \Phi_6(x) = x^2-x+1.
$$

\subsubsection{$\lambda_6$}

The smallest Salem number $\lambda_6$ is the largest real root of the Salem polynomial
$$
P(x) = x^6-x^4-x^3-x^2+1.
$$
Note that $P(1)P(-1) = -1$. The trace polynomial of $P$ is 
$$
R(t) = t^3-4t-1.
$$
This has two roots $\tau_1 \approx -1.86$ and $\tau_2 \approx -0.25$ in the interval $[-2,2]$ and $R'(\tau_1) > 0$ whereas $R'(\tau_2) < 0$.
We compute
$$
{\rm Res}(P,\Phi_1) = -1, \quad {\rm Res}(P,\Phi_2) = 1, \quad {\rm Res}(P,\Phi_3) = 4,\quad {\rm Res}(P,\Phi_4) = 1, \quad {\rm Res}(P,\Phi_6) = 16,
$$
so the only $2$-feasible prime for $P$ is $2$ and the $(2,2)$-feasible polynomials are $\Phi_3$ and $\Phi_6$.

\begin{proposition} \label{prop:lambda6}
Let $P$ be the minimal polynomial of $\lambda_6$.
There is no $P$-lattice $(L_1,f_1)$ of signature $(1,5)$ such that $f_1$ extends to an isometry of $L = U^3 \oplus A_1^2$ along a primitive embedding $L_1 \hookrightarrow L$.
\end{proposition}
\begin{proof}
Consider any primitive embedding $L_1 \hookrightarrow L$. Let $L_2 = L_1^{\perp} \subseteq L$, so that $L$ is obtained by gluing $L_1$ and $L_2$. Seeking a contradiction, assume that $f_1$ glues with an isometry $f_2$ of $L_2$ to an isometry $f$ of $L$. Since $L_2$ is positive definite, $f_2$ has finite order.
By \Cref{cor:feasible.primes}, the gluing can only happen at $2$.

First, assume there is no gluing. Since $L_2$ is positive definite of rank $2$, we have ${\rm disc}(L_2) \geq 3$. On the other hand, ${\rm disc}(U^3 \oplus A_1^2) =4$, hence $L_1$ is unimodular, which is impossible since it has signature $(1,5)$.

Finally, assume there is gluing at $2$. Then, $L_2$ is a $\Phi_3$- or $\Phi_6$-lattice. Both cases are excluded in the same way and we only explain the $\Phi_3$-case: The trace polynomial of $\Phi_3$ is $R =t+1$, so that $\mathcal{O}_R = \mathbb{Z}$. 
Note that $\Phi_3(1) = 3$, $\Phi_3(-1) = 1$, and $\mathcal{O}_{\Phi_3}$ has class number $1$, so by \Cref{thm: classification of P}, we have $L_2 \cong L_0(a)$ for some $a \in \mathbb{Z}$. By \Cref{lem: discriminant twists}, we have ${\rm disc}(L_0(a)) = 3a^2$. Since there is no gluing at $3$, we thus have $3 \mid {\rm disc}(L) = 4$, which is absurd.
\end{proof}

\subsubsection{$\lambda'_6$}
The second smallest Salem number $\lambda_6'$ is the largest real root of the Salem polynomial
$$
P(x) = x^6-x^5 - x^3 -x+1.
$$
We have $P(1) = -1$ and $P(-1) = 5$. The trace polynomial of $P$ is 
$$
R(t) = t^3-t^2-3t + 1.
$$
This has two roots $\tau_1 \approx -1.48$ and $\tau_2 \approx 0.31$ in the interval $[-2,2]$ and $R'(\tau_1) > 0$ whereas $R'(\tau_2) < 0$. 
We compute
$$
{\rm Res}(P,\Phi_1) = -1, \quad {\rm Res}(P,\Phi_2) = 5, \quad {\rm Res}(P,\Phi_3) =4,\quad {\rm Res}(P,\Phi_4) = 1, \quad {\rm Res}(P,\Phi_6) = 4,
$$
so the $2$-feasible primes for $P$ are $2$ and $5$. The $(2,2)$-feasible polynomials are $\Phi_3$ and $\Phi_6$, and the unique $(2,5)$-feasible polynomial is $\Phi_2$.

\begin{proposition} \label{prop:lambda.6'}
Let $P$ be the minimal polynomial of $\lambda_6'$.
Let $(L_1,f_1)$ be a $P$-lattice of signature $(1,5)$. Assume that $f_1$ extends to an isometry of $L = U^3 \oplus A_1^2$ along a primitive embedding $L_1 \subseteq L$. Then, the following hold:
\begin{enumerate}
    \item $(L_1,f_1)$ is unique up to isomorphism of $P$-lattices.
    \item $L_1 \cong U \oplus A_4$.
\end{enumerate}
\end{proposition}

\begin{proof}
Let $L_2 = L_1^{\perp} \subseteq L$. Let $f$ be the extension of $f_1$ to $L$ and let $f_2 = f|_{L_2}$, which has finite order because $L_2$ is positive definite. By \Cref{cor:feasible.primes}, the gluing can only happen at $2$ or $5$. By the same argument as in \Cref{prop:lambda6}, the cases where there is no gluing or gluing at $2$ cannot appear.

So, there must be gluing at $5$ and only at $5$. Since $\Phi_2=x+1$ is the only $(2,5)$-feasible polynomial, it follows that $f_2$ has order $2$.

The lattice $L_2$ is even, so ${\rm disc}(L_2) = 4ac - b^2$ for integers $a,b,c \in \mathbb{Z}$ with $a,c > 0$, so in particular ${\rm disc}(L_2) \in \{0,3\}~{\rm mod}~4$. As ${\rm disc}(L) = 4$ and gluing happens only at $5$, we have ${\rm disc}(L_2) = 2^m \cdot 5^n$ for some $m \leq 2$. Then, $5 = 1 ~{\rm mod}~4$ implies that $m = 2$.

Therefore, ${\rm disc}(L_1)$ is a power of $5$ and the gluing group $H_1$ is all of $A_{L_1}$. It is well-known that $\mathcal{O}_P$ (resp. $\mathcal{O}_R$) is the full ring of integers of $K$ (resp. $k$) and both fields have class number $1$ (see e.g. \cite{lmfdb}). By \Cref{thm: classification of P} and \Cref{lem: discriminant twists}, we get that $L_1 \cong L_0(a)$ with $a\in \ko_R$ lying over a power of $5$.

Now, since $f_2$ has order $2$, $f_2^2$ acts as the identity on $L_2$, hence on the gluing group $H_2 \subseteq A_{L_2}$. Thus, $f_1^2$ acts as the identity on $H_1$. On the other hand, by \Cref{lem: discriminant twists}, we know that
$$
A_{L_1} \cong \mathcal{O}_P/a(x-x^{-1}) \cong \mathbb{Z}[x]/(a(x-x^{-1}),P(x)) \cong  \mathbb{Z}[x]/(a(x^5-x^4-x^2+x-1),P(x))
$$
where $f_1$ acts as multiplication by $x$, and so $(x^2-1) = 0\in A_{L_1}$. Thus, there exists $h \in \mathbb{Z}[x]$ such that
$$
x^2-1 =ah(x^5-x^4-x^2+x-1) ~ {\rm mod} ~ P(x)
$$
We compute the resultants
$$
{\rm Res}(P,x^2-1) = -5, \quad {\rm Res}(P,x^5-x^4-x^2+x-1) = -5,
$$
and so ${\rm Res}(P,a) = \pm 1$. Hence, $a \in \mathcal{O}_P^{\times} \cap \mathcal{O}_R = \mathcal{O}_R^{\times}$. 

Recall that by \Cref{cor:parametrizing.twists} the isomorphism classes of twists $L_0(a)$ with $a\in \ko_R^\times$ are parametrized by the quotient $\ko_R^\times/{\rm N}_{K/k}(\ko_P^\times)$, which we can describe explicitly.
By \cite[Number Field 3.3.148.1]{lmfdb}, the units in $\ko_R$ form an abelian group generated by $-1, t$ and $t^2 -2$. The norm map ${\rm N}_{K/k}\colon \ko_P^\times \to \ko_R^\times$ sends $t$ to $t^2$, $t^2-2$ to $(t^2-2)^2$, and
\begin{eqnarray*}
{\rm N}_{K/k}(x^5-1) = (x^5-1)(x^{-5}-1) = -x^5 +2 - x^{-5} 
= -t^5 +5t^3 - 5t +2 = - t^3 +2t = - t(t^2-2),
\end{eqnarray*}
so the quotient $\ko_R^\times/{\rm N}_{K/k}(\ko_P^\times)$ is generated by $-1$ and $t$. Since the extension $K/k$ has precisely $3$ ramified places (namely, the finite place $5$ and the two archimedean places that ramify in $K$), by \Cref{rmk:countingunits} we thus have
$$\ko_R^\times/{\rm N}_{K/k}(\ko_P^\times) \cong (\ZZ/2\ZZ)^2 = \langle -1 ,t \rangle.$$
Now $L_1$ has signature $(1,5)$, so we must have $a(\tau_1) < 0$ and $a(\tau_2) > 0$ by \Cref{prop:signature.twist}, where we recall that $\tau_1 \approx -1.48$ and $\tau_2 \approx 0.31$. By the explicit description above, the only class in $\ko_R^\times/{\rm N}_{K/k}(\ko_P^\times)$ with these signs is given by $t$, so $(L_1,f_1)$ is unique up to isomorphism.

To identify $L_1$ with $U \oplus A_4$, we argue as follows: Since the discriminant of $L_1$ is prime, the length of $A_{L_1}$ is $1$. Hence $\ell(A_{L_1})\le \rk(L_1)-3=3$, so $L_1$ contains a copy of $U$, and $L_1\cong U\oplus M$ for a negative definite lattice $M$ of rank $4$ and discriminant $5$. Now the classification in \cite[Table~0]{conway.sloane.small} shows that $M \cong A_4$.
\end{proof}

\section{Minimum positive entropy of complex projective hyper-Kähler manifolds}

In this section we compute the minimal dynamical degree $>1$ attained by birational transformations of complex projective hyper-Kähler manifolds of the known types, as in \Cref{thm:intro.1}.
Throughout the section, we work over $\CC$.

\subsection{${\rm K3}^{[n]}$ and ${\rm OG}10$ deformation types}

Take a K3 surface $S$ with an automorphism of dynamical degree $\lambda_{10}$, which exists by \cite{mcmullen.inventiones}. Then $S^{[n]}$ and $\widetilde{M}_{v}(S,H)$ with $v=(2,0,-2)\in \widetilde{H}(S,\ZZ)$ and $H$ a $v$-generic polarization are, respectively, a ${\rm K3}^{[n]}$ and an ${\rm OG}10$ manifold with a birational automorphism with dynamical degree $\lambda_{10}$ by \Cref{thm:induced.automorphisms}. In the first case the induced birational automorphism is in fact biregular.

\subsection{Generalized Kummer type}
The maximal Picard rank of a hyper-Kähler manifold of generalized Kummer type is $5$, so the dynamical degree of a birational automorphism is, if greater than $1$, at least $\lambda_4$. By \cite[Theorem~1.3]{mcmullen.glue} there is an abelian surface $S$ with an automorphism with dynamical degree $\lambda_4$, so by \Cref{thm:induced.automorphisms} the Kummer manifold ${\rm Kum}^n(S)$ associated to $S$ admits an automorphism with dynamical degree $\lambda_4$.

\subsection{The ${\rm OG}6$ deformation type}

Set $L_{{\rm OG}_6} \coloneqq U^3 \oplus A_1^2$, which is the second integral cohomology group of hyper-Kähler manifolds of ${\rm OG}6$ type. For any projective hyper-Kähler manifold $X$ of ${\rm OG}6$ type, its Picard lattice $\Pic(X)$ is a primitive hyperbolic sublattice of $L_{{\rm OG}_6}$, hence of rank at most $6$. The goal of the section is to prove the following:

\begin{theorem} \label{thm:main}
Let $\lambda_6'$ be the second smallest Salem number of degree $6$, $X$ a projective hyper-Kähler manifold of type ${\rm OG}6$, and $f$ a birational automorphism of $X$.
\begin{enumerate}
    \item If $\lambda(f)>1$, then $\lambda(f)\ge \lambda_6'$.
    \item Up to isomorphism there exists a unique projective hyper-Kähler manifold $X^\dagger$ of ${\rm OG}6$ type admitting $f\in \Bir(X^\dagger)$ with $\lambda(f)=\lambda_6'$. Moreover, $\Pic(X^\dagger)\cong U\oplus A_4$.
\end{enumerate}
\end{theorem}

The crux of the proof is to use the calculations on $P$-lattices carried out in \Cref{sec:2.feasible}.
Before going into the proof of the theorem, we prove some preliminary important results.

\begin{lemma} \label{lemma:orthogonal.complements}
Let $L = U \oplus A_4$. Then, up to the action of ${\rm O}(L_{{\rm OG}_6})$, there exists a unique primitive embedding $L \hookrightarrow L_{{\rm OG}_6}$.
\end{lemma}
\begin{proof}
Denote by $T$ the orthogonal complement of some primitive embedding $L\hookrightarrow L_{{\rm OG}_6}$, by $H_1\subseteq A_L$, $H_2\subseteq A_T$ and $\gamma\colon H_1 \xrightarrow{\sim} H_2$ the gluing data. If $h=|H_1|=|H_2|$, then
$$4=\disc(L_{{\rm OG}_6})=\frac{\disc(L)\cdot \disc(T)}{h^2}=5\frac{\disc(T)}{h^2}.$$
Moreover $h\mid \disc(L)=5$, so $h\in \{1,5\}$. If $h=1$, then the discriminant of $T$ is not an integer, a contradiction. Hence $h=5$ and $\disc(T)=20$. By \cite[Table~0]{conway.sloane.small}, the only positive definite, even rank $2$ lattices of discriminant $20$ are the decomposable lattice $[2]\oplus [10]$ and the indecomposable lattice
$$\begin{pmatrix}
    4 &2\\
    2 &6
\end{pmatrix}.$$
The discriminant group of the first lattice does not contain an element of order $5$ and norm $\frac{4}{5}$ or $\frac{6}{5}$, so it does not glue with $L$. The second one, call it $T$, has a discriminant group with a unique subgroup of order $5$, generated by an element $v_2$ of norm $\frac{4}{5}$. The only two gluings of $L$ and $T$ glue $v_1\in A_L$ of norm $-\frac{4}{5}$ with either $v_2$ or $-v_2$, but since $\{\pm 1\}\subseteq {\rm O}(A_T)$ is in the image of ${\rm O}(T)$, there is a unique gluing up to isometry. It is straightforward to check that the gluing is $2$-elementary of signature $(3,5)$ and length $2$, thus isomorphic to $L_{{\rm OG}_6}$.
\end{proof}

By the surjectivity of the period map \cite[Theorem 8.1]{huybrechts.basic}, there is thus a hyper-Kähler manifold $X$ of type ${\rm OG}6$ with $\Pic(X) \cong U \oplus A_4$. Note that $U \oplus A_4$ is the lattice associated to the over-extended Dynkin diagram of type $A_4^{++}$: 
\begin{center}
\begin{tikzpicture}[
    node/.style={circle, draw, fill=white, inner sep=0pt, minimum size=6pt},
    lab/.style={font=\small}
  ]

  \node[node] (a0) at (180:1)  {};
  \node[node] (a1) at (108:1)  {};
  \node[node] (a2) at (36:1)   {};
  \node[node] (a3) at (-36:1)  {};
  \node[node] (a4) at (-108:1) {};

  \node[node] (am) at (-2,0) {};

  \draw (a0) -- (a1) -- (a2) -- (a3) -- (a4) -- (a0);
  \draw (am) -- (a0);

  \node[lab, below]       at (am.south) {$\alpha_{-1}$};
  \node[lab, below left]  at (a0.south) {$\alpha_0$};
  \node[lab, above]       at (a1.north) {$\alpha_1$};
  \node[lab, right]       at (a2.east)  {$\alpha_2$};
  \node[lab, right]       at (a3.east)  {$\alpha_3$};
  \node[lab, below]       at (a4.south) {$\alpha_4$};
\end{tikzpicture}
\end{center}
By Vinberg's algorithm \cite{Vinberg}, we get that the group ${\rm O}^+(U \oplus A_4)$ of positive isometries of $\Pic(X)$ decomposes as
$$
{\rm O}^+(U \oplus A_4) \cong W(A_4^{++}) \rtimes \mathbb{Z}/2\mathbb{Z},
$$
where $W(A_4^{++})$ is both the Weyl group of $(-2)$-reflections associated to $U \oplus A_4$ and the Coxeter group associated to the above diagram $A_4^{++}$. 

Since ${\rm disc}(U \oplus A_4) = 5$, the Picard group $\Pic(X)$ contains no primitive vectors of divisibility $2$. Thus, by \Cref{thm:Torelli.OG6}, the birational Kähler cone $\mathcal{BK}_X$ is the full positive cone of $X$. The walls of the Kähler cone $\mathcal{K}_X$ are the ones associated to the $6$ fundamental $(-2)$-roots in the above diagram.

\begin{proposition} \label{prop:computation.of.aut}
Let $X$ be a hyper-Kähler manifold of ${\rm OG}6$ type with $\Pic(X)\cong U\oplus A_4$. Then, there are short exact sequences
\begin{eqnarray*}
&0 \to (\ZZ/2\ZZ)^8 \to {\rm Bir}(X) \to W(A_4^{++}) \rtimes \mathbb{Z}/2\mathbb{Z} \to 0 \\
 & 0 \to (\ZZ/2\ZZ)^8 \to {\rm Aut}(X) \to \mathbb{Z}/2\mathbb{Z}  \to 0.
\end{eqnarray*}
\end{proposition}
\begin{proof}
By \Cref{thm:Torelli.OG6} and the discussion above, it suffices to show that the homomorphism
$$\Or_\Hdg^+(X) \to \Or^+(\Pic(X))$$
given by restriction is an isomorphism. Set $L\coloneqq \Pic(X)$ and $T\coloneqq {\rm T}(X)$. We need to show that any $\varphi\in \Or^+(L)$ extends uniquely to a Hodge isometry of $X$. Observe that every isometry of $L$ acts as $\pm \id$ on the discriminant group $A_L$, since $\Or(A_L)=\Or(\langle -\frac{4}{5} \rangle) = \{\pm \id\}$. Let $\varphi$ be a positive isometry of $L$ acting as $\pm \id$ on $A_L$; then $\varphi$ extends to a Hodge isometry of $H^2(X,\ZZ)$ acting as $\pm \id$ on $T$. We claim that this extension is unique. The transcendental lattice $T$ only admits isometries of order $\le 2$, so the (cyclic) group of Hodge isometries is $\{\pm {\rm id}\}$. The gluing of $L$ and $T$ identifies $A_L$ as the $5$-torsion subgroup of $A_T$, and therefore the only extension of $\varphi$ to a Hodge isometry of $X$ is the one acting as $\pm \id$ on $T$.
\end{proof}

\begin{corollary} \label{prop:unique.OG6}
Up to isomorphism, there exists a unique hyper-Kähler manifold $X$ of ${\rm OG}6$ type with $\Pic(X)\cong U \oplus A_4$.
\end{corollary}
\begin{proof}
By \Cref{lemma:orthogonal.complements}, the Picard lattice $L\coloneqq \Pic(X)\cong U\oplus A_4$ determines the full Hodge structure on $H^2(X,\ZZ)\cong L_{{\rm OG}_6}$ up to complex conjugation. In fact, for the transcendental lattice $T$ determined in \Cref{lemma:orthogonal.complements}, reflection along the generator of square $4$ is an orientation reversing isometry that extends to $L_{{\rm OG}6}$, hence the Hodge structure on $L_{{\rm OG}6}$ is uniquely determined by $L$. Therefore the Torelli theorem (cf. \Cref{thm:Torelli.OG6}) asserts that there is a unique hyper-Kähler manifold $X$ of ${\rm OG}6$ type with $\Pic(X)\cong U\oplus A_4$ up to isomorphism.
\end{proof}

We can finally prove the main result of the section.

\begin{proof}[Proof of \Cref{thm:main}]
For part (1) it suffices to show that $\lambda(f) \ne \lambda_6$ for every birational transformation of a projective hyper-Kähler manifold $X$ of type ${\rm OG}6$. Since $\Pic(X)$ is hyperbolic of rank at most $6$, if $\lambda(f)=\lambda_6$ then $\Pic(X)$ is a $P$-lattice, where $P$ is the minimal polynomial of $\lambda_6$, but this is impossible by \Cref{prop:lambda6}.

For part (2), let $X$ be a projective hyper-Kähler manifold of type ${\rm OG}6$ admitting a birational automorphism $f$ with $\lambda(f)=\lambda_6'$. Denote by $\varphi$ the isometry of $\Pic(X)$ induced by $f$.
By \Cref{prop:lambda.6'} it follows that $\Pic(X)\cong U\oplus A_4$ so $X$ is unique up to isomorphism by \Cref{prop:unique.OG6}.
Conversely, if $X$ satisfies $\Pic(X)\cong U\oplus A_4$, then by \Cref{prop:computation.of.aut} the unique (up to conjugation) isometry of $\Pic(X)$ with spectral radius $\lambda_6'$ is induced by a birational automorphism of $X$.
\end{proof}

\begin{remark}
By the recent \cite{FMS}, there exists a \emph{non-projective} hyper-Kähler manifold of type ${\rm OG}6$ admitting an automorphism with dynamical degree $\lambda_6$.
\end{remark}

We conclude the section with some remarks on this unique manifold $X^{\dagger}$ of ${\rm OG}6$ type and some open questions.

\begin{remark}
\begin{enumerate}
    \item How many $f\in {\rm Bir}(X^{\dagger})$ with dynamical degree $\lambda_6'$ are there up to conjugation? We know that the action of $f$ on $H^2(X^{\dagger},\mathbb{Z})$ is unique up to conjugation, but to understand the conjugacy classes in ${\rm Bir}(X^{\dagger})$, we have to understand the structure of the extension
    $$
    0 \to (\ZZ/2\ZZ)^8 \to {\rm Bir}(X^{\dagger}) \to W(A_4^{++}) \rtimes \mathbb{Z}/2\mathbb{Z} \to 0 
    $$
    and in particular the representation $W(A_4^{++}) \to \GL(8,\FF_2)$.

    \item Since $\Aut(X^{\dagger})$ is finite, no $f\in \Bir(X^{\dagger})$ with dynamical degree equal to $\lambda_6'$ is an automorphism. This shows that there is no automorphism of complex projective hyper-Kähler manifolds of type ${\rm OG}6$ with dynamical degree $\lambda_6'$. It would be interesting to compute the minimum dynamical degree $>1$ attained by automorphisms of complex projective hyper-Kähler manifolds of type ${\rm OG}6$.
    
    \item The hyper-Kähler manifold $X^{\dagger}$ cannot be birational to an ${\rm OG}6$ manifold obtained as the symplectic resolution of an Albanese fiber of a moduli space of sheaves on an abelian surface by \cite[Theorem~1.1]{grossi.induced.OG6}, since $\Pic(X^{\dagger})$ does not contain any vector of square $-2$ and divisibility $2$. Similarly, $X^{\dagger}$ does not arise from the Mongardi--Rapagnetta--Sacc\`a construction \cite{mongardi.rapagnetta.sacca}, since $\Pic(X^{\dagger})$ does not contain an orthogonal direct summand isomorphic to $A_1$. It would therefore be interesting to investigate explicit projective models of $X^{\dagger}$.
\end{enumerate}
\end{remark}

\section{Realizing $\lambda_6$ in positive characteristic} \label{sec:posChar}
We will work over an algebraically closed field $k$ of characteristic $p > 0$.
The goal of this section is to realize $\lambda_6$, the largest real root of the Salem polynomial
$$P(x)=x^6-x^4-x^3-x^2+1,$$
as the first dynamical degree of a birational automorphism of generalized Kummer varieties and ${\rm OG}6$ varieties over $k$. To this end, we study automorphisms of abelian surfaces realizing $\lambda_6$. First, note that $\lambda_6$ can only be realized on an abelian surface $S$ if its Picard rank attains the maximal value $6$, and then $S$ is supersingular. We will first study the endomorphism algebra of the superspecial abelian surface, then derive consequences for automorphisms of supersingular abelian surfaces, and then apply this to ${\rm OG}6$ and ${\rm Kum}^n$.

\subsection{Realizing $\lambda_6$ on the Tate module}
Assume that $S \cong E \times E$ is the superspecial abelian surface, where $E$ is a supersingular elliptic curve \cite[Section 1.6]{LiOort}. Its endomorphism algebra is isomorphic to $M_2(D_{p,\infty})$, where $D_{p,\infty}\cong {\rm End}^0(E)$ is the (unique up to isomorphism) quaternion algebra over $\QQ$ ramified at $p$ and at $\infty$.

The faithful action of the endomorphism ring ${\rm End}(S)$ on the Tate module $T_\ell(S)$ induces an embedding
$${\rm End}^0(S) \otimes_\QQ \QQ_\ell \hookrightarrow {\rm End}(T_\ell(S) \otimes_{\ZZ_\ell} \QQ_\ell) \cong {\rm End}(H^1_\et(S,\QQ_\ell)). $$
Using the identification $H^2_\et(S,\QQ_\ell) \cong \bigwedge^2{H^1_\et(S,\QQ_\ell)}$ we obtain an explicit relation between the characteristic polynomials of the actions of an automorphism of $S$ on $H^1_\et(S,\QQ_\ell)$ and $H^2_\et(S,\QQ_\ell)$.

\begin{lemma} \label{lemma:passing.from.H1.to.H2}
Let $\phi$ be an automorphism of an abelian surface $S$.
The dynamical degree of $\phi$ is $\lambda_6$ if and only if the action of $\phi$ on $H^1_\et(S,\QQ_\ell)$ has characteristic polynomial $x^4\pm x+1$ or $x^4\pm x^3+1$.
\end{lemma}
\begin{proof}
Let
$$Q(x) = x^4 + ax^3 + bx^2 + cx + d = (x-\alpha_1)(x-\alpha_2)(x-\alpha_3)(x-\alpha_4)$$
be the characteristic polynomial of $\phi^*$ on $H^1_\et(S,\QQ_\ell)$, with $\alpha_i\in \overline{\QQ}$. Since $H^2_\et(S,\QQ_\ell) \cong \bigwedge^2{H^1_\et(S,\QQ_\ell)}$, the roots of the characteristic polynomial of the action of $\phi$ on $H^2_\et(S,\QQ_\ell)$ are $\{\alpha_i \alpha_j\}_{1\le i\le j \le 4}$. A straightforward computation shows that
$$\prod_{1\le i < j\le 4}{(x-\alpha_i\alpha_j)} = x^6 - b x^5 + (ac - d) x^4 - (a^2 d + c^2 - 2bd) x^3 + d(ac - d) x^2 - bd^2 x + d^3,$$
and by assumption this polynomial coincides with $P(x)$. We deduce that $b=0$, $d=1$, $ac=0$ and $a^2+c^2=1$, leading to the four possible polynomials $x^4\pm x+1$ and $x^4\pm x^3 +1$.
\end{proof}

Note that the roots of the four possible polynomials $Q$ in \Cref{lemma:passing.from.H1.to.H2} are related through the automorphisms $x \mapsto -x$ and $x \mapsto \frac{1}{x}$, so the isomorphism class of the corresponding number field $F\coloneqq \QQ[x]/(Q(x))$ of degree $4$ is independent of the choice of $Q$. For simplicity, we fix $Q = x^4+x+1$ in what follows. Note that all roots of $Q(x)$ are complex.

\begin{proposition} \label{prop:equivalent.conditions.splitting}
Let $F\coloneqq \QQ[x]/(x^4+x+1)$ and $A\coloneqq M_2(D_{p,\infty})$. The following are equivalent:
\begin{enumerate}
    \item There is an embedding $F \hookrightarrow A$.
    \item The field extension $F/\QQ$ splits $A$, i.e. $A\otimes_\QQ F \cong M_4(F)$.
    \item The polynomial $Q(x)$ has no roots in $\QQ_p$.
    \item The polynomial $Q(x)$ has no roots in $\FF_p$ or $p=229$.
\end{enumerate}
\end{proposition}
\begin{proof}
The equivalence of (1) and (2) is classical, but let us review it. Assume that there is an embedding $F \hookrightarrow A$. Then $A$ is an $F$-vector space of dimension $4$, and the homomorphism of central simple algebras
$$\begin{array}{cccc}
     \varphi\colon &A \otimes_\QQ F &\to &{\rm End}_F(A)\cong M_4(F)\\
     &a \otimes t &\mapsto &(\varphi_t\colon x \mapsto axt)
\end{array}$$
is injective, since $A\otimes_\QQ F$ is simple and the homomorphism $\varphi$ is non-zero. Observing that $\dim_F(A\otimes_\QQ F) = 16 = \dim_F(M_4(F))$ we conclude that $\varphi$ is an isomorphism.

Conversely, assume that $A\otimes_\QQ F \cong M_4(F)$, and consider the vector space $V\coloneqq F^4$ over $F$. The central simple algebra $A$ acts on $V$ via the inclusion $A\hookrightarrow A \otimes_\QQ F \cong M_4(F)$. Hence $V$ is a (left) $A$-module, and $\dim_\QQ(V)=\dim_\QQ(A)=16$, hence $V\cong A$ as a (left) $A$-module, since $A$ is simple. Similarly, $F$ acts on $V$ via the inclusion $F\hookrightarrow A \otimes_\QQ F \cong M_4(F)$, and clearly the actions of $A$ and $F$ on $V$ commute. This implies that $F$ acts as $A$-module endomorphisms of $V$, so
$$F \hookrightarrow {\rm End}_A(V)\cong {\rm End}_A(A) \cong A^{\rm op}$$
and thus
$$F \cong F^{\rm op} \hookrightarrow A.$$

The equivalence of (3) and (4) follows from Hensel's lemma, since the discriminant of $Q(x)$ is the prime $229$, and a direct check shows that the roots of $Q(x)$ modulo $229$ do not lift to roots in $\QQ_{229}$.

It remains to show the equivalence of (2) and (3).
We use the local-global principle for central simple algebras (the Albert--Brauer--Hasse--Noether theorem). The local invariants of $A$ (and of $D_{p,\infty})$, given by the homomorphisms ${\rm inv}_v\colon {\rm Br}(\QQ) \to \QQ/\ZZ$ for every place $v$, are $\frac{1}{2}$ at $p$ and $\infty$ and $0$ at every other place, and base changing with an extension $F_w$ of $\QQ_v$ multiplies the local invariants by the degree $[F_w : \QQ_v]$. Therefore $F$ splits $A$ if and only if, for every place $w$ of $F$ over $p$ and $\infty$, the local degree $[F_w:\QQ_v]$ is a multiple of $2$.

For $v=\infty$ this is clear, since $F$ admits no real embeddings (all four roots of $Q(x)$ are complex). Hence it suffices to look at $v=p$. The places $w$ of $F$ lying over $p$ correspond to the factors of $Q(x)$ over $\QQ_p$. Since $[F:\QQ]=4$, all local extensions $F_w/\QQ_p$ have even degree if and only if $Q(x)$ has no roots in $\QQ_p$.
\end{proof}

\begin{remark}
By Chebotarev density there are infinitely many primes such that $Q(x)$ has no roots in $\QQ_p$. The first such primes are $2,7,13,31,37$.
\end{remark}

\subsection{Realizing $\lambda_6$ on abelian surfaces}
\Cref{prop:equivalent.conditions.splitting} shows that if $\lambda_6$ is realized on some abelian surface in characteristic $p$, then $Q(x) = x^4 + x +1$ has no roots in $\mathbb{Q}_p$. In fact, this condition is also sufficient:

\begin{theorem} \label{thm:lambda6.abelian}
The following are equivalent:
\begin{enumerate}
\item $Q(x)$ has no roots in $\mathbb{F}_p$ or $p = 229$.
\item There exists an abelian surface over an algebraically closed field $k$ of characteristic $p$ admitting an automorphism $f$ with $\lambda(f)=\lambda_6$.
\item There exists an abelian surface over $\overline{\mathbb{F}}_p$ admitting an automorphism $f$ with $\lambda(f)=\lambda_6$.
\end{enumerate}
\end{theorem}

\begin{proof}
The implication $(2) \Rightarrow (1)$ follows from \Cref{lemma:passing.from.H1.to.H2} and \Cref{prop:equivalent.conditions.splitting}, together with the fact that $\lambda(f) = \lambda_6$ implies $\rho(S) = 6$ hence ${\rm End}^0(S) \cong M_2(D_{p,\infty})$.

The implication $(3) \Rightarrow (2)$ is clear, so we may focus on $(1) \Rightarrow (3)$. If $(1)$ holds, it follows from \Cref{prop:equivalent.conditions.splitting} that there is an embedding $F\hookrightarrow A\coloneqq M_2(D_{p,\infty})$.
Let $E$ be a supersingular elliptic curve over $\overline{\FF}_p$, and set $\Gamma\coloneqq F\cap{\rm End}(E\times E)\subseteq A$. Then $\Gamma$ is an order in $F$.
By Serre's tensor construction \cite[Theorem~6.5]{yu.maximal.orders}, the abelian surface
$$S\coloneqq\ko_F\otimes_\Gamma(E\times E)$$
is isogenous to $E\times E$ and admits an embedding $\ko_F\hookrightarrow{\rm End}(S)$.
Let $\alpha\in\ko_F^\times$ be a root of $Q$. Multiplication by $\alpha$ induces an automorphism $\phi\in\Aut(S)$. Since $H^1_{\et}(S,\QQ_\ell)$ is one-dimensional over $F\otimes_\QQ\QQ_\ell$, the characteristic polynomial of $\phi^*$ on $H^1_{\mathrm{\acute et}}(S,\QQ_\ell)$ is $Q$. The claim now follows from \Cref{lemma:passing.from.H1.to.H2}.
\end{proof}

\subsection{Realizing $\lambda_6$ on ${\rm OG}6$ and ${\rm Kum}^n$}
By \cite{fu.li.zou.supersingular} and \cite{fu.supersingular}, the construction of ${\rm OG}6$ works if $p \geq 3$ and that of ${\rm Kum}^n$ works if $p \nmid (n+1)$. The $\ell$-adic version of \Cref{thm:induced.automorphisms} is clear for ${\rm K3}^{[n]}$ and $\Kum^n$-varieties. For ${\rm OG}6$ varieties, the construction of induced
birational automorphisms extends to this setting: an automorphism of the abelian surface $S$ fixing the origin acts on the moduli space $X\coloneqq \widetilde K_{v}(S,H)$, with $v=(2,0,-2)\in \widetilde{H}^2_\et(S,\QQ_\ell)$, possibly by changing the polarization $H$, and the wall-crossing birational equivalences of \cite[Proposition~3.4]{fu.li.zou.supersingular} allow us to identify the resulting moduli spaces. This gives a homomorphism
$$\Aut(S) \to \Bir(X),$$
since the wall-crossing identifications agree on the common locus of stable sheaves.
By \cite[Theorem~2.10~and~its~proof]{fu.li.zou.supersingular} the induced action on second rational $\ell$-adic cohomology is the same as in characteristic zero, and therefore as in \Cref{thm:induced.automorphisms} we deduce that the first dynamical degrees are preserved under the homomorphism $\Aut(S) \to \Bir(X)$.

Combining this with \Cref{thm:lambda6.abelian}, we get the following results on the realizability of $\lambda_6$ on these varieties.

\begin{theorem} \label{thm:nonliftableOG6}
Let $p > 2$ be a prime such that the polynomial $x^4+x+1$ has no roots in $\FF_p$ (e.g. $p=7,13,31,37,\ldots$) or $p = 229$. Then, there exists a supersingular ${\rm OG}6$ variety $X$ over $\overline{\FF}_p$ admitting a birational automorphism $f$ with $\lambda(f)=\lambda_6$. The pair $(X,f)$ does not lift to characteristic $0$.
\end{theorem}

\begin{theorem}\label{thm:nonliftableKumn}
Let $p $ be a prime such that the polynomial $x^4+x+1$ has no roots in $\FF_p$ (e.g. $p=2,7,13,31,37,\ldots$) or $p = 229$ and let $n \geq 2$ be an integer with $p \nmid (n+1)$. Then, there exists a supersingular ${\rm Kum}^n$-variety $X$ over $\overline{\FF}_p$ admitting a biregular automorphism $f$ with $\lambda(f)=\lambda_6$. The pair $(X,f)$ does not lift to characteristic $0$.
\end{theorem}

Here, we say that a pair $(X,f)$, where $X$ is a smooth projective hyper-K\"ahler variety of type $\Gamma$ over an algebraically closed field $k$ of characteristic $p > 0$ and $f \in {\rm Bir}(X)$ is a birational automorphism \emph{lifts to characteristic $0$} if there exists the following data:
\begin{itemize}
\item A DVR $R$ of characteristic $0$ with residue field $k$ and $T = {\rm Spec}~R$.
\item A smooth projective morphism $\mathcal{X} \to T$ with special fiber $\mathcal{X}_k$ and geometric generic fiber $\mathcal{X}_{\bar{\eta}}$ of type $\Gamma$.
\item An isomorphism $\iota \colon \mathcal{X}_k \to X$ over $k$.
\item A birational automorphism $\tilde{f}$ of $\mathcal{X}$ over $T$ such that $\tilde{f}$ is defined on an open subset $\mathcal{U}$ whose complement is of codimension at least $2$ in every fiber and such that $\iota \circ \tilde{f}_k \circ \iota^{-1} = f$.
\end{itemize}

By relative purity \cite[Cycle, 2.2.8]{SGA4.5}, the specialization isomorphism $H^2_{\et}(\mathcal{X}_{\bar{\eta}},\mathbb{Z}_{\ell}) \cong H^2_{\et}(\mathcal{X}_k,\mathbb{Z}_{\ell})$ in $\ell$-adic cohomology \cite[Corollaire 2.2]{SGA4} is equivariant with respect to the actions of $f$ and $\tilde{f}$, hence $\lambda(f) = \lambda(\tilde{f}_{\bar{\eta}})$. Since $\lambda_6$ is not realized on ${\rm OG}6$ and ${\rm Kum}^n$ over $\mathbb{C}$, the pairs $(X,f)$ do not lift.

\begin{question}
Does $(X,f^n)$ lift to characteristic $0$ for some $n > 1$?
\end{question}

\medskip
\noindent
\textbf{AI disclosure.}
We used AI to conduct bibliographic searches and to proofread and polish earlier versions of this article.

\section*{Appendix A: Small Salem numbers}

\renewcommand{\arraystretch}{1.2}
\begin{table} [H]
\centering 
\begin{tabular}{|c|c|} 
\hline
Salem number & Minimal polynomial \\ \hline
$\lambda_{10} \approx 1.177$ & $x^{10} + x^9- x^7-x^6-x^5-x^4-x^3+x+1$ \\
$\lambda_6 \approx 1.401$ & $x^6-x^4-x^3-x^2+1$ \\
$\lambda_6' \approx 1.506 $ & $x^6-x^5-x^3-x+1$ \\
$\tau_8 \approx 1.582$ &  $x^6 - x^4 - 2x^3 - x^2 + 1$ \\
$\lambda_4 \approx 1.722$ & $x^4-x^3-x^2-x+1$ \\
\hline
\end{tabular}
\caption{Some small Salem numbers}
\label{tableSalem}
\end{table}

\printbibliography

@article {gross.mcmullen,
    AUTHOR = {Gross, Benedict H. and McMullen, Curtis T.},
     TITLE = {Automorphisms of even unimodular lattices and unramified
              {S}alem numbers},
   JOURNAL = {J. Algebra},
  FJOURNAL = {Journal of Algebra},
    VOLUME = {257},
      YEAR = {2002},
    NUMBER = {2},
     PAGES = {265--290},
      ISSN = {0021-8693,1090-266X},
   MRCLASS = {11H56 (14J50 20B25 20B27)},
  MRNUMBER = {1947324},
MRREVIEWER = {Gabriele\ Nebe},
       DOI = {10.1016/S0021-8693(02)00552-5},
       URL = {https://doi.org/10.1016/S0021-8693(02)00552-5},
}

@article{diller.favre,
 author = {Diller, J. and Favre, C.},
 title = {Dynamics of bimeromorphic maps of surfaces},
 fjournal = {American Journal of Mathematics},
 journal = {Am. J. Math.},
 issn = {0002-9327},
 volume = {123},
 number = {6},
 pages = {1135--1169},
 year = {2001},
 language = {English},
 doi = {10.1353/ajm.2001.0038},
 url = {muse.jhu.edu/journals/american_journal_of_mathematics/toc/ajm123.6.html},
 zbMATH = {1708599},
 Zbl = {1112.37308}
}

@misc{fu.tate,
 author = {Lie Fu and Xuanlin Huang and Zhiyuan Li},
 title = {Supersingular {Tate} conjecture for irreducible symplectic varieties of known types: {I}},
 year = {2026},
 howpublished = {Preprint, {arXiv}:2609.38801 [math.{AG}] (2026)},
 url = {https://arxiv.org/abs/2609.38801},
 arXiv = {arXiv:2609.38801}
}

@incollection{huybrechtstorelli,
 author = {Huybrechts, Daniel},
 title = {A global {Torelli} theorem for hyperk{\"a}hler manifolds},
 booktitle = {S\'eminaire Bourbaki. Volume 2010/2011. Expos\'es 1027--1042. Avec table par noms d'auteurs de 1948/49 \`a 2009/10},
 isbn = {978-2-85629-351-5},
 pages = {375--403},
 year = {2012},
 publisher = {Paris: Soci{\'e}t{\'e} Math{\'e}matique de France (SMF)},
 language = {English},
 zbMATH = {6149588},
 Zbl = {1272.32014}
}

@article{Friedman,
 author = {Friedman, Robert and Qin, Zhenbo},
 title = {Flips of moduli spaces and transition formulas for {Donaldson} polynomial invariants of rational surfaces},
 fjournal = {Communications in Analysis and Geometry},
 journal = {Commun. Anal. Geom.},
 issn = {1019-8385},
 volume = {3},
 number = {1},
 pages = {11--83},
 year = {1995},
 language = {English},
 doi = {10.4310/CAG.1995.v3.n1.a2},
 zbMATH = {856912},
 Zbl = {0861.14032}
}

@misc{ling,
 author = {Yun Ling},
 title = {A {Strong} {Global} {Torelli} theorem for {OG6} type varieties},
 year = {2026},
 howpublished = {Preprint, {arXiv}:2609.28939 [math.{AG}] (2026)},
 url = {https://arxiv.org/abs/2609.28939},
 arXiv = {arXiv:2609.28939}
}

@article{blanc.cantat,
 author = {Blanc, J{\'e}r{\'e}my and Cantat, Serge},
 title = {Dynamical degrees of birational transformations of projective surfaces},
 fjournal = {Journal of the American Mathematical Society},
 journal = {J. Am. Math. Soc.},
 issn = {0894-0347},
 volume = {29},
 number = {2},
 pages = {415--471},
 year = {2016},
 language = {English},
 doi = {10.1090/jams831},
 zbMATH = {6552401},
 Zbl = {1394.14011}
}

@misc{FMS,
 author = {Eva Bayer-Fluckiger and Stevell Muller and Matthias Sch{\"u}tt},
 title = {Dynamical degrees of automorphisms of non-projective hyperk{\"a}hler manifolds},
 year = {2026},
 howpublished = {Preprint, {arXiv}:2610.14243 [math.{AG}] (2026)},
 url = {https://arxiv.org/abs/2610.14243},
 arXiv = {arXiv:2610.14243}
}

@article{OguisoMCM,
 author = {Oguiso, Keiji},
 title = {Bimeromorphic automorphism groups of non-projective hyperk{\"a}hler manifolds-a note inspired by {C}.{T}. {McMullen}},
 fjournal = {Journal of Differential Geometry},
 journal = {J. Differ. Geom.},
 issn = {0022-040X},
 volume = {78},
 number = {1},
 pages = {163--191},
 year = {2008},
 language = {English},
 doi = {10.4310/jdg/1197320605},
 zbMATH = {5275503},
 Zbl = {1141.14021}
}

@misc{SGA4.5,
 author = {Deligne, Pierre},
 title = {Cohomologie etale: les points de depart. ({Redige} par {J}. {F}. {Boutot})},
 year = {1977},
 language = {French},
 howpublished = {Semin. {Geom}. algebr. {Bois}-{Marie}, {SGA} 4 1/2, {Lect}. {Notes} {Math}. 569, 4-75 (1977).},
 doi = {10.1007/bfb0091516},
 zbMATH = {3544190},
 Zbl = {0349.14008}
}

@book{SGA4,
 editor = {Artin, M. and Grothendieck, A. and Verdier, J. L. and Deligne, P. and Saint-Donat, Bernard},
 title = {S{\'e}minaire de g{\'e}om{\'e}trie alg{\'e}brique du {Bois}-{Marie} 1963--1964. {Th{\'e}orie} des topos et cohomologie {\'e}tale des sch{\'e}mas ({SGA} 4). {Un} s{\'e}minaire dirig{\'e} par {M}. {Artin}, {A}. {Grothendieck}, {J}. {L}. {Verdier}. {Avec} la collaboration de {P}. {Deligne}, {B}. {Saint}-{Donat}. {Tome} 3. {Expos{\'e}s} {IX} {\`a} {XIX}},
 fseries = {Lecture Notes in Mathematics},
 series = {Lect. Notes Math.},
 issn = {0075-8434},
 volume = {305},
 year = {1973},
 publisher = {Springer, Cham},
 language = {French},
 doi = {10.1007/BFb0070714},
 zbMATH = {3387252},
 Zbl = {0245.00002}
}

@book{Narkiewicz,
 author = {Narkiewicz, W{\l}adys{\l}aw},
 title = {Elementary and analytic theory of algebraic numbers},
 edition = {3rd ed.},
 fseries = {Springer Monographs in Mathematics},
 series = {Springer Monogr. Math.},
 issn = {1439-7382},
 isbn = {3-540-21902-1},
 year = {2004},
 publisher = {Berlin: Springer},
 language = {English},
 zbMATH = {2107000},
 Zbl = {1159.11039}
}

@article{Vinberg,
 author = {Vinberg, E. B.},
 title = {On groups of unit elements of certain quadratic forms},
 fjournal = {Mathematics of the USSR, Sbornik},
 journal = {Math. USSR, Sb.},
 issn = {0025-5734},
 volume = {16},
 pages = {17--35},
 year = {1972},
 language = {English},
 doi = {10.1070/SM1972v016n01ABEH001346},
 zbMATH = {3397785},
 Zbl = {0252.20054}
}

@article {mcmullen.inventiones,
    AUTHOR = {McMullen, Curtis T.},
     TITLE = {Automorphisms of projective {K}3 surfaces with minimum
              entropy},
   JOURNAL = {Invent. Math.},
  FJOURNAL = {Inventiones Mathematicae},
    VOLUME = {203},
      YEAR = {2016},
    NUMBER = {1},
     PAGES = {179--215},
      ISSN = {0020-9910,1432-1297},
   MRCLASS = {14J28 (11R06 14J50 32H50 37B40)},
  MRNUMBER = {3437870},
MRREVIEWER = {Shigeyuki\ Kondo},
       DOI = {10.1007/s00222-015-0590-z},
       URL = {https://doi.org/10.1007/s00222-015-0590-z},
}

@article {mcmullen.dynamics,
    AUTHOR = {McMullen, Curtis T.},
     TITLE = {Dynamics on {$K3$} surfaces: {S}alem numbers and {S}iegel
              disks},
   JOURNAL = {J. Reine Angew. Math.},
  FJOURNAL = {Journal f\"ur die Reine und Angewandte Mathematik. [Crelle's
              Journal]},
    VOLUME = {545},
      YEAR = {2002},
     PAGES = {201--233},
      ISSN = {0075-4102,1435-5345},
   MRCLASS = {37F25 (11F06 32H50 32J15 32Q15 37C40)},
  MRNUMBER = {1896103},
MRREVIEWER = {Serge\ Cantat},
       DOI = {10.1515/crll.2002.036},
       URL = {https://doi.org/10.1515/crll.2002.036},
}

@misc{lmfdb,

  author       = {The {LMFDB Collaboration}},
  title        = {The {L}-functions and modular forms database},
  howpublished = {\url{https://www.lmfdb.org}},
  year         = {2026},
  note         = {[Online; accessed 26 October 2026]},
}

@misc{BFGS,
 author = {Eva Bayer-Fluckiger and Bert van Geemen and Matthias Sch{\"u}tt},
 title = {{K3} surfaces with real or complex multiplication},
 year = {2026},
 howpublished = {Preprint, {arXiv}:2401.04072 [math.{AG}] (2026)},
 url = {https://arxiv.org/abs/2401.04072},
 arXiv = {arXiv:2401.04072}
}

@misc{lehmerEnriques,
 author = {Gebhard Martin and Giacomo Mezzedimi and Davide Cesare Veniani},
 title = {The {Enriques} surface of minimal entropy},
 year = {2025},
 howpublished = {Preprint, {arXiv}:2511.21286 [math.{AG}] (2025)},
 url = {https://arxiv.org/abs/2511.21286},
 arXiv = {arXiv:2511.21286}
}

@article{brandhorst.elkies,
 author = {Brandhorst, Simon and Elkies, Noam D.},
 title = {Equations for a {{\(K3\)}} {Lehmer} map},
 fjournal = {Journal of Algebraic Geometry},
 journal = {J. Algebr. Geom.},
 issn = {1056-3911},
 volume = {32},
 number = {4},
 pages = {641--675},
 year = {2023},
 language = {English},
 doi = {10.1090/jag/810},
 zbMATH = {7739104},
 Zbl = {1535.14088}
}

@article{bedford.kim,
 author = {Bedford, Eric and Kim, Kyounghee},
 title = {Periodicities in linear fractional recurrences: degree growth of birational surface maps},
 fjournal = {Michigan Mathematical Journal},
 journal = {Mich. Math. J.},
 issn = {0026-2285},
 volume = {54},
 number = {3},
 pages = {647--670},
 year = {2006},
 language = {English},
 doi = {10.1307/mmj/1163789919},
 zbMATH = {5373796},
 Zbl = {1171.37023}
}

@article{oguiso.yu,
 author = {Oguiso, Keiji and Yu, Xun},
 title = {Minimum positive entropy of complex {Enriques} surface automorphisms},
 fjournal = {Duke Mathematical Journal},
 journal = {Duke Math. J.},
 issn = {0012-7094},
 volume = {169},
 number = {18},
 pages = {3565--3606},
 year = {2020},
 language = {English},
 doi = {10.1215/00127094-2020-0033},
 zbMATH = {7322631},
 Zbl = {1461.14052}
}

@article{mcmullen.blowups,
 author = {McMullen, Curtis T.},
 title = {Dynamics on blowups of the projective plane},
 fjournal = {Publications Math{\'e}matiques},
 journal = {Publ. Math., Inst. Hautes {\'E}tud. Sci.},
 issn = {0073-8301},
 volume = {105},
 pages = {49--89},
 year = {2007},
 language = {English},
 doi = {10.1007/s10240-007-0004-x},
 url = {https://eudml.org/doc/104225},
 zbMATH = {5223501},
 Zbl = {1143.37033}
}

@article{beauville,
 author = {Beauville, Arnaud},
 title = {Vari{\'e}t{\'e}s k{\"a}hleriennes dont la premi{\`e}re classe de {Chern} est nulle},
 fjournal = {Journal of Differential Geometry},
 journal = {J. Differ. Geom.},
 issn = {0022-040X},
 volume = {18},
 pages = {755--782},
 year = {1983},
 language = {French},
 doi = {10.4310/jdg/1214438181},
 zbMATH = {3853948},
 Zbl = {0537.53056}
}

@article{Mossinghoff,
 author = {Mossinghoff, Michael J. and Rhin, Georges and Wu, Qiang},
 title = {Minimal {Mahler} measures},
 fjournal = {Experimental Mathematics},
 journal = {Exp. Math.},
 issn = {1058-6458},
 volume = {17},
 number = {4},
 pages = {451--458},
 year = {2008},
 language = {English},
 doi = {10.1080/10586458.2008.10128872},
 zbMATH = {5587811},
 Zbl = {1194.11100}
}

@article{lin.shinder,
 author = {Lin, Hsueh-Yung and Shinder, Evgeny},
 title = {Motivic invariants of birational maps},
 fjournal = {Annals of Mathematics. Second Series},
 journal = {Ann. Math. (2)},
 issn = {0003-486X},
 volume = {199},
 number = {1},
 pages = {445--478},
 year = {2024},
 language = {English},
 doi = {10.4007/annals.2024.199.1.6},
 zbMATH = {7782634},
 Zbl = {1547.14021}
}

@article {conway.sloane.small,
    AUTHOR = {Conway, J. H. and Sloane, N. J. A.},
     TITLE = {Low-dimensional lattices. {I}. {Q}uadratic forms of small
              determinant},
   JOURNAL = {Proc. Roy. Soc. London Ser. A},
  FJOURNAL = {Proceedings of the Royal Society. London. Series A.
              Mathematical, Physical and Engineering Sciences},
    VOLUME = {418},
      YEAR = {1988},
    NUMBER = {1854},
     PAGES = {17--41},
      ISSN = {0962-8444,2053-9169},
   MRCLASS = {11H06},
  MRNUMBER = {953276},
MRREVIEWER = {O.\ H.\ K\"orner},
}

@incollection{fu.supersingular,
 author = {Fu, Lie and Li, Zhiyuan},
 title = {Supersingular irreducible symplectic varieties},
 booktitle = {Rationality of varieties. Proceedings of the conference, Island of Schiermonnikoog, The Netherlands, spring 2019},
 isbn = {978-3-030-75420-4; 978-3-030-75423-5; 978-3-030-75421-1},
 pages = {147--200},
 year = {2021},
 publisher = {Cham: Birkh{\"a}user},
 language = {English},
 doi = {10.1007/978-3-030-75421-1_7},
 zbMATH = {7610311},
 Zbl = {1497.14076}
}

@book{LiOort,
 author = {Li, Ke-Zheng and Oort, Frans},
 title = {Moduli of supersingular abelian varieties},
 fseries = {Lecture Notes in Mathematics},
 series = {Lect. Notes Math.},
 issn = {0075-8434},
 volume = {1680},
 isbn = {3-540-63923-3},
 year = {1998},
 publisher = {Berlin: Springer},
 language = {English},
 doi = {10.1007/BFb0095931},
 zbMATH = {1116599},
 Zbl = {0920.14021}
}

@article{mongardi.wandel.induced,
 author = {Mongardi, G. and Wandel, M.},
 title = {Induced automorphisms on irreducible symplectic manifolds},
 fjournal = {Journal of the London Mathematical Society. Second Series},
 journal = {J. Lond. Math. Soc., II. Ser.},
 issn = {0024-6107},
 volume = {92},
 number = {1},
 pages = {123--143},
 year = {2015},
 language = {English},
 doi = {10.1112/jlms/jdv012},
 zbMATH = {6483988},
 Zbl = {1400.14109}
}

@article {mongardi.wandel,
    AUTHOR = {Mongardi, Giovanni and Wandel, Malte},
     TITLE = {Automorphisms of {O}'{G}rady's manifolds acting trivially on
              cohomology},
   JOURNAL = {Algebr. Geom.},
  FJOURNAL = {Algebraic Geometry},
    VOLUME = {4},
      YEAR = {2017},
    NUMBER = {1},
     PAGES = {104--119},
      ISSN = {2313-1691,2214-2584},
   MRCLASS = {14J50 (14C05 14D06 14J28 14K30)},
  MRNUMBER = {3592467},
MRREVIEWER = {Ziyu\ Zhang},
       DOI = {10.14231/AG-2017-005},
       URL = {https://doi.org/10.14231/AG-2017-005},
}

@incollection {o.grady.theta,
    AUTHOR = {O'Grady, Kieran G.},
     TITLE = {Theta groups and projective models of hyperk\"ahler varieties},
 BOOKTITLE = {Perspectives on four decades of algebraic geometry. {V}ol. 2.
              {I}n memory of {A}lberto {C}ollino},
    SERIES = {Progr. Math.},
    VOLUME = {352},
     PAGES = {249--280},
 PUBLISHER = {Birkh\"auser/Springer, Cham},
      YEAR = {[2025] \copyright 2025},
      ISBN = {978-3-031-66233-1; 978-3-031-66234-8},
   MRCLASS = {14J42},
  MRNUMBER = {4866853},
       DOI = {10.1007/978-3-031-66234-8\_5},
       URL = {https://doi.org/10.1007/978-3-031-66234-8_5},
}

@article {mongardi.rapagnetta,
    AUTHOR = {Mongardi, Giovanni and Rapagnetta, Antonio},
     TITLE = {Monodromy and birational geometry of {O}'{G}rady's sixfolds},
   JOURNAL = {J. Math. Pures Appl. (9)},
  FJOURNAL = {Journal de Math\'ematiques Pures et Appliqu\'ees. Neuvi\`eme
              S\'erie},
    VOLUME = {146},
      YEAR = {2021},
     PAGES = {31--68},
      ISSN = {0021-7824,1776-3371},
   MRCLASS = {14D05 (14E30 14J40)},
  MRNUMBER = {4197280},
MRREVIEWER = {Alex\ Degtyarev},
       DOI = {10.1016/j.matpur.2020.12.006},
       URL = {https://doi.org/10.1016/j.matpur.2020.12.006},
}

@incollection {markman.survey,
    AUTHOR = {Markman, Eyal},
     TITLE = {A survey of {T}orelli and monodromy results for
              holomorphic-symplectic varieties},
 BOOKTITLE = {Complex and differential geometry},
    SERIES = {Springer Proc. Math.},
    VOLUME = {8},
     PAGES = {257--322},
 PUBLISHER = {Springer, Heidelberg},
      YEAR = {2011},
      ISBN = {978-3-642-20299-5},
   MRCLASS = {14D07 (14J15 32G20 53C26)},
  MRNUMBER = {2964480},
MRREVIEWER = {Kieran\ G.\ O'Grady},
       DOI = {10.1007/978-3-642-20300-8\_15},
       URL = {https://doi.org/10.1007/978-3-642-20300-8_15},
}

@article {grossi.induced.OG6,
    AUTHOR = {Grossi, Annalisa},
     TITLE = {Induced birational transformations on {O}'{G}rady's sixfolds},
   JOURNAL = {J. Lond. Math. Soc. (2)},
  FJOURNAL = {Journal of the London Mathematical Society. Second Series},
    VOLUME = {105},
      YEAR = {2022},
    NUMBER = {1},
     PAGES = {665--690},
      ISSN = {0024-6107,1469-7750},
   MRCLASS = {14J50 (14J42 14K30)},
  MRNUMBER = {4411336},
MRREVIEWER = {Tatiana\ M.\ Bandman},
       DOI = {10.1112/jlms.12538},
       URL = {https://doi.org/10.1112/jlms.12538},
}

@article {mongardi.rapagnetta.sacca,
    AUTHOR = {Mongardi, Giovanni and Rapagnetta, Antonio and Sacc\`a,
              Giulia},
     TITLE = {The {H}odge diamond of {O}'{G}rady's six-dimensional example},
   JOURNAL = {Compos. Math.},
  FJOURNAL = {Compositio Mathematica},
    VOLUME = {154},
      YEAR = {2018},
    NUMBER = {5},
     PAGES = {984--1013},
      ISSN = {0010-437X,1570-5846},
   MRCLASS = {14J40 (14E07 14F05)},
  MRNUMBER = {3798592},
MRREVIEWER = {Ziyu\ Zhang},
       DOI = {10.1112/S0010437X1700803X},
       URL = {https://doi.org/10.1112/S0010437X1700803X},
}

@article {fu.li.zou.supersingular,
    AUTHOR = {Fu, Lie and Li, Zhiyuan and Zou, Haitao},
     TITLE = {Supersingular {O}'{G}rady varieties of dimension six},
   JOURNAL = {Int. Math. Res. Not. IMRN},
  FJOURNAL = {International Mathematics Research Notices. IMRN},
      YEAR = {2022},
    NUMBER = {11},
     PAGES = {8769--8802},
      ISSN = {1073-7928,1687-0247},
   MRCLASS = {14J42 (14E08 14F99 32Q15)},
  MRNUMBER = {4425849},
MRREVIEWER = {Salvatore\ Floccari},
       DOI = {10.1093/imrn/rnaa349},
       URL = {https://doi.org/10.1093/imrn/rnaa349},
}

@book {lang.cyclotomic,
    AUTHOR = {Lang, Serge},
     TITLE = {Cyclotomic fields {I} and {II}},
    SERIES = {Graduate Texts in Mathematics},
    VOLUME = {121},
   EDITION = {second},
      NOTE = {With an appendix by Karl Rubin},
 PUBLISHER = {Springer-Verlag, New York},
      YEAR = {1990},
     PAGES = {xviii+433},
      ISBN = {0-387-96671-4},
   MRCLASS = {11-02 (11R18 11R20 11S40 11T22)},
  MRNUMBER = {1029028},
MRREVIEWER = {T.\ Mets\"ankyl\"a},
       DOI = {10.1007/978-1-4612-0987-4},
       URL = {https://doi.org/10.1007/978-1-4612-0987-4},
}

@article {perego.rapagnetta.deformation,
    AUTHOR = {Perego, Arvid and Rapagnetta, Antonio},
     TITLE = {Deformation of the {O}'{G}rady moduli spaces},
   JOURNAL = {J. Reine Angew. Math.},
  FJOURNAL = {Journal f\"ur die Reine und Angewandte Mathematik. [Crelle's
              Journal]},
    VOLUME = {678},
      YEAR = {2013},
     PAGES = {1--34},
      ISSN = {0075-4102,1435-5345},
   MRCLASS = {14J60 (14D20 14F05)},
  MRNUMBER = {3056101},
MRREVIEWER = {Georg\ Hein},
       DOI = {10.1515/CRELLE.2011.191},
       URL = {https://doi.org/10.1515/CRELLE.2011.191},
}

@article{cantat,
 author = {Cantat, Serge},
 title = {Dynamics of automorphisms of complex projective surfaces},
 fjournal = {Comptes Rendus de l'Acad{\'e}mie des Sciences. S{\'e}rie I. Math{\'e}matique},
 journal = {C. R. Acad. Sci., Paris, S{\'e}r. I, Math.},
 issn = {0764-4442},
 volume = {328},
 number = {10},
 pages = {901--906},
 year = {1999},
 language = {French},
 doi = {10.1016/S0764-4442(99)80294-8},
 zbMATH = {1309344},
 Zbl = {0943.37021}
}

@article {o.grady.OG6,
    AUTHOR = {O'Grady, Kieran G.},
     TITLE = {A new six-dimensional irreducible symplectic variety},
   JOURNAL = {J. Algebraic Geom.},
  FJOURNAL = {Journal of Algebraic Geometry},
    VOLUME = {12},
      YEAR = {2003},
    NUMBER = {3},
     PAGES = {435--505},
      ISSN = {1056-3911,1534-7486},
   MRCLASS = {14D20 (32J18 32J27)},
  MRNUMBER = {1966024},
MRREVIEWER = {Zhenbo\ Qin},
       DOI = {10.1090/S1056-3911-03-00323-0},
       URL = {https://doi.org/10.1090/S1056-3911-03-00323-0},
}

@article {o.grady.OG10,
    AUTHOR = {O'Grady, Kieran G.},
     TITLE = {Desingularized moduli spaces of sheaves on a {$K3$}},
   JOURNAL = {J. Reine Angew. Math.},
  FJOURNAL = {Journal f\"ur die Reine und Angewandte Mathematik. [Crelle's
              Journal]},
    VOLUME = {512},
      YEAR = {1999},
     PAGES = {49--117},
      ISSN = {0075-4102,1435-5345},
   MRCLASS = {14J60 (14D20 14J28)},
  MRNUMBER = {1703077},
MRREVIEWER = {Jean-Marc\ Dr\'ezet},
       DOI = {10.1515/crll.1999.056},
       URL = {https://doi.org/10.1515/crll.1999.056},
}

@article {yoshioka.notes,
    AUTHOR = {Yoshioka, K\= ota},
     TITLE = {Some notes on the moduli of stable sheaves on elliptic
              surfaces},
   JOURNAL = {Nagoya Math. J.},
  FJOURNAL = {Nagoya Mathematical Journal},
    VOLUME = {154},
      YEAR = {1999},
     PAGES = {73--102},
      ISSN = {0027-7630,2152-6842},
   MRCLASS = {14J60 (14D20 14J27)},
  MRNUMBER = {1689173},
MRREVIEWER = {Jun\ Li},
       DOI = {10.1017/S0027763000025319},
       URL = {https://doi.org/10.1017/S0027763000025319},
}

@article {rapagnetta.topological,
    AUTHOR = {Rapagnetta, Antonio},
     TITLE = {Topological invariants of {O}'{G}rady's six dimensional
              irreducible symplectic variety},
   JOURNAL = {Math. Z.},
  FJOURNAL = {Mathematische Zeitschrift},
    VOLUME = {256},
      YEAR = {2007},
    NUMBER = {1},
     PAGES = {1--34},
      ISSN = {0025-5874,1432-1823},
   MRCLASS = {14F45 (14D20 14J60)},
  MRNUMBER = {2282256},
MRREVIEWER = {Zhenbo\ Qin},
       DOI = {10.1007/s00209-006-0022-2},
       URL = {https://doi.org/10.1007/s00209-006-0022-2},
}

@article {rapagnetta.beauville,
    AUTHOR = {Rapagnetta, Antonio},
     TITLE = {On the {B}eauville form of the known irreducible symplectic
              varieties},
   JOURNAL = {Math. Ann.},
  FJOURNAL = {Mathematische Annalen},
    VOLUME = {340},
      YEAR = {2008},
    NUMBER = {1},
     PAGES = {77--95},
      ISSN = {0025-5831,1432-1807},
   MRCLASS = {14D20 (14D06 14J60 32Q15)},
  MRNUMBER = {2349768},
MRREVIEWER = {Zhenbo\ Qin},
       DOI = {10.1007/s00208-007-0139-6},
       URL = {https://doi.org/10.1007/s00208-007-0139-6},
}

@article {verbitsky.torelli,
    AUTHOR = {Verbitsky, Misha},
     TITLE = {Mapping class group and a global {T}orelli theorem for
              hyperk\"ahler manifolds},
      NOTE = {Appendix A by Eyal Markman},
   JOURNAL = {Duke Math. J.},
  FJOURNAL = {Duke Mathematical Journal},
    VOLUME = {162},
      YEAR = {2013},
    NUMBER = {15},
     PAGES = {2929--2986},
      ISSN = {0012-7094,1547-7398},
   MRCLASS = {53C26 (32G13)},
  MRNUMBER = {3161308},
MRREVIEWER = {Graeme\ Wilkin},
       DOI = {10.1215/00127094-2382680},
       URL = {https://doi.org/10.1215/00127094-2382680},
}

@article {huybrechts.basic,
    AUTHOR = {Huybrechts, Daniel},
     TITLE = {Compact hyper-{K}\"ahler manifolds: basic results},
   JOURNAL = {Invent. Math.},
  FJOURNAL = {Inventiones Mathematicae},
    VOLUME = {135},
      YEAR = {1999},
    NUMBER = {1},
     PAGES = {63--113},
      ISSN = {0020-9910,1432-1297},
   MRCLASS = {32J27 (14J40 32G20 32Q15 53C26)},
  MRNUMBER = {1664696},
MRREVIEWER = {I.\ Dolgachev},
       DOI = {10.1007/s002220050280},
       URL = {https://doi.org/10.1007/s002220050280},
}

@article {hassett.tschinkel.hodge,
    AUTHOR = {Hassett, Brendan and Tschinkel, Yuri},
     TITLE = {Hodge theory and {L}agrangian planes on generalized {K}ummer
              fourfolds},
   JOURNAL = {Mosc. Math. J.},
  FJOURNAL = {Moscow Mathematical Journal},
    VOLUME = {13},
      YEAR = {2013},
    NUMBER = {1},
     PAGES = {33--56, 189},
      ISSN = {1609-3321,1609-4514},
   MRCLASS = {14C34 (14J32 53D12)},
  MRNUMBER = {3112215},
MRREVIEWER = {Vicente\ Mu\~noz},
       DOI = {10.17323/1609-4514-2013-13-1-33-56},
       URL = {https://doi.org/10.17323/1609-4514-2013-13-1-33-56},
}

@article {boissiere.sarti.note,
    AUTHOR = {Boissi\`ere, Samuel and Sarti, Alessandra},
     TITLE = {A note on automorphisms and birational transformations of
              holomorphic symplectic manifolds},
   JOURNAL = {Proc. Amer. Math. Soc.},
  FJOURNAL = {Proceedings of the American Mathematical Society},
    VOLUME = {140},
      YEAR = {2012},
    NUMBER = {12},
     PAGES = {4053--4062},
      ISSN = {0002-9939,1088-6826},
   MRCLASS = {14C05 (14J50 32Q99 58C10)},
  MRNUMBER = {2957195},
MRREVIEWER = {Lucio\ Guerra},
       DOI = {10.1090/S0002-9939-2012-11277-8},
       URL = {https://doi.org/10.1090/S0002-9939-2012-11277-8},
}

@article {boissiere.NWS.sarti,
    AUTHOR = {Boissi\`ere, Samuel and Nieper-Wi\ss kirchen, Marc and Sarti,
              Alessandra},
     TITLE = {Higher dimensional {E}nriques varieties and automorphisms of
              generalized {K}ummer varieties},
   JOURNAL = {J. Math. Pures Appl. (9)},
  FJOURNAL = {Journal de Math\'ematiques Pures et Appliqu\'ees. Neuvi\`eme
              S\'erie},
    VOLUME = {95},
      YEAR = {2011},
    NUMBER = {5},
     PAGES = {553--563},
      ISSN = {0021-7824,1776-3371},
   MRCLASS = {14J50 (14L30)},
  MRNUMBER = {2786223},
MRREVIEWER = {Stefan\ Schr\"oer},
       DOI = {10.1016/j.matpur.2010.12.003},
       URL = {https://doi.org/10.1016/j.matpur.2010.12.003},
}

@article {felisetti.giovenzana.grossi,
    AUTHOR = {Felisetti, Camilla and Giovenzana, Franco and Grossi,
              Annalisa},
     TITLE = {O'{G}rady tenfolds as moduli spaces of sheaves},
   JOURNAL = {Forum Math. Sigma},
  FJOURNAL = {Forum of Mathematics. Sigma},
    VOLUME = {12},
      YEAR = {2024},
     PAGES = {Paper No. e60, 20},
      ISSN = {2050-5094},
   MRCLASS = {14J42 (14E07 14J50)},
  MRNUMBER = {4744060},
MRREVIEWER = {Arnaud\ Beauville},
       DOI = {10.1017/fms.2024.46},
       URL = {https://doi.org/10.1017/fms.2024.46},
}

@article {oguiso.remark,
    AUTHOR = {Oguiso, Keiji},
     TITLE = {A remark on dynamical degrees of automorphisms of
              hyperk\"ahler manifolds},
   JOURNAL = {Manuscripta Math.},
  FJOURNAL = {Manuscripta Mathematica},
    VOLUME = {130},
      YEAR = {2009},
    NUMBER = {1},
     PAGES = {101--111},
      ISSN = {0025-2611,1432-1785},
   MRCLASS = {32J27 (14J28 32J25 53C26)},
  MRNUMBER = {2533769},
MRREVIEWER = {Keizo\ Hasegawa},
       DOI = {10.1007/s00229-009-0271-6},
       URL = {https://doi.org/10.1007/s00229-009-0271-6},
}

@article{yu.maximal.orders,
 author = {Yu, Chia-Fu},
 title = {On the existence of maximal orders},
 fjournal = {International Journal of Number Theory},
 journal = {Int. J. Number Theory},
 issn = {1793-0421},
 volume = {7},
 number = {8},
 pages = {2091--2114},
 year = {2011},
 doi = {10.1142/S1793042111005003},
}

@article{mcmullen.glue,
 author = {McMullen, Curtis T.},
 title = {{{\(K3\)}} surfaces, entropy and glue},
 fjournal = {Journal f{\"u}r die Reine und Angewandte Mathematik},
 journal = {J. Reine Angew. Math.},
 issn = {0075-4102},
 volume = {658},
 pages = {1--25},
 year = {2011},
 doi = {10.1515/CRELLE.2011.048},
 url = {nrs.harvard.edu/urn-3:HUL.InstRepos:9918806},
}

@incollection{bayer.fluckiger.lattices.number.fields,
 author = {Bayer-Fluckiger, Eva},
 title = {Lattices and number fields},
 booktitle = {Algebraic geometry: Hirzebruch 70. Proceedings of the algebraic geometry conference in honor of F. Hirzebruch's 70th birthday, Stefan Banach International Mathematical Center, Warszawa, Poland, May 11--16, 1998},
 isbn = {0-8218-1149-5},
 pages = {69--84},
 year = {1999},
 publisher = {Providence, RI: American Mathematical Society},
 language = {English},
 zbMATH = {1408268},
 Zbl = {0951.11016}
}

@incollection{bayer.fluckiger.ideal.lattices,
 author = {Bayer-Fluckiger, Eva},
 title = {Ideal lattices.},
 booktitle = {A panorama in number theory or The view from Baker's garden. Based on a conference in honor of Alan Baker's 60th birthday, Zurich, Switzerland, 1999},
 isbn = {0-521-80799-9},
 pages = {168--184},
 year = {2002},
 publisher = {Cambridge: Cambridge University Press},
 language = {English},
 zbMATH = {1981152},
 Zbl = {1043.11057}
}

\end{document}